\documentclass[11pt,a4paper]{article}
\usepackage{amsfonts}
\usepackage{bbm}
\usepackage{amscd}
\usepackage{mathrsfs}
\usepackage[reqno]{amsmath}
\usepackage{amssymb,amsthm,upref,amscd}
\usepackage[usenames,dvipsnames]{color}
\usepackage[numbers,sort&compress]{natbib}

\DeclareMathSizes{8.5}{8}{6}{5}
\usepackage[colorlinks=true,linkcolor=Red,citecolor=Green]{hyperref}
\usepackage{color}
\textwidth 160mm \textheight 240mm \theoremstyle{plain}

\numberwithin{equation}{section}

\def\R{\mathbb{R}}

\def\R{\mathbb{R}}

 \newtheorem{lemma}{Lemma}[section]
 \newtheorem{theorem}[lemma]{Theorem}
 \newtheorem{proposition}[lemma]{Proposition}
 
 \newtheorem{remark}[lemma]{Remark}

 \newcommand{\dd}{\mathrm{d}}

 \def\be#1\ee{\begin{equation}#1\end{equation}}
 \def\bea#1\eea{\begin{eqnarray}#1\end{eqnarray}}
 \def\bean#1\eean{\begin{eqnarray*}#1\end{eqnarray*}}

 \catcode`\@=11
 \newskip\centrer \centrer=0pt plus 1000pt minus 1000pt
 \def\ALIGNER#1\aligner
 {\let\\=\cr
 $$\displ@y \tabskip=\centrer
 \halign to\displaywidth{\hfil$\@lign\displaystyle{##}$\tabskip=0pt
 &$\@lign\displaystyle{{}##}$\hfil\tabskip=\centrer
 &\llap{$\@lign##$}\tabskip=0pt\crcr#1\crcr}$$}

 \catcode`\@=12

\begin{document}

\title{Analytic branches and uniqueness of positive normalized solutions for
quasilinear Schr\"odinger equations}
\author{Chengcheng Wu\thanks{School of Mathematical Sciences, Shanxi University, Taiyuan 030006,
China\newline
\texttt{wuchengcheng@amss.ac.cn}}
\and Yanyan Liu\thanks{Corresponding author. School of Mathematics and Statistics, Beijing
Technology and Business University, Beijing 100048, China\newline
\texttt{liuyanyan@amss.ac.cn}}
\and Yulan Tang\thanks{School of Mathematical Sciences, Capital Normal University, Beijing
100048, China\newline
\texttt{tangyulan@cnu.edu.cn}}}
\date{}
\maketitle

\begin{abstract}
We study the uniqueness of positive normalized solutions to the quasilinear
Schr\"{o}dinger equation
\begin{equation*}
-\Delta u-u\Delta (|u|^{2})+\lambda u=|u|^{p-2}u\quad \text{in }\mathbb{R}^{N},
\end{equation*}%
where $N\geq 2$ and $2<p<2\cdot 2^{\ast }$. For $2\leq N\leq 4$ and $%
2<p<4+4/N$, the set of masses admitting two positive radial solutions with
the same energy is discrete in $(0,\infty )$. A key ingredient is to
construct a real analytic branch of rescaled solutions although the
nonlinearity may not be analytic at the origin. \medskip


\end{abstract}

%\thanks{}

\thispagestyle{empty}

\section{Introduction}

We consider the problem of uniqueness of positive solutions of prescribed
mass for the quasilinear Schr\"{o}dinger equation
\begin{equation}
-\Delta u-u\Delta (|u|^{2})+\lambda u=|u|^{p-2}u\ \ \text{in}\ \mathbb{R}%
^{N},\ \ N\geq 2,  \label{eq:1.1}
\end{equation}%
where $2<p<2\cdot 2^{\ast }$, with $2^{\ast }=2N/(N-2)$ if $N\geq 3$ and $%
2^{\ast }=\infty $ if $N=2$. Here the parameter $\lambda $ appears as a
Lagrange multiplier and is not a priori known. We recall that if $u(x)$
satisfies \eqref{eq:1.1}, $\phi (t,x)=e^{i\lambda t}u(x)$ is a standing
wave to the following time-dependent quasilinear Schr\"{o}dinger equation
\begin{equation}
i\partial _{t}\phi +\Delta \phi +\Delta (|\phi |^{2})\phi +|\phi |^{p-2}\phi
=0,\ \ (t,x)\in \R\times \R^{N},  \label{eq:intro_time_dependent}
\end{equation}%
which appears in dissipative quantum mechanics, in plasma physics and in
fluid mechanics; see \cite{MR870992,kurihara1981large,MR727767} and the
references therein. Since the $L^{2}$ norm is a preserved quantity of the
evolution, the variational characterization of such solutions is
often a strong help to analyze their orbital stability.

The existence of constrained critical points of \eqref{eq:1.1} has been
widely investigated in the last ten years; we refer the interested reader to
\cite%
{MR2646070,MR3369266,JeanjeanZhangZhong2025,LiZou2023,YangZhao2025,ZhangChenWang2023}
and to the references therein. However, only a few works are concerned with
the uniqueness of normalized solutions. For each fixed $\lambda >0$, the
uniqueness and non-degeneracy of positive solutions to \eqref{eq:1.1} were
proved in \cite[Theorem 1.2]{MR5014262}. But this does not imply the
uniqueness of positive normalized solutions since several Lagrange
multipliers may share the same mass. In \cite{HajaiejSong2025}, Hajaiej and
Song proved the uniqueness of normalized ground states with the help of the
strict monotonicity of the global solution branch with respect to $L^{2}$\
norm. Otherwise the equations considered in \cite[Theorem 1.1]%
{HajaiejSong2025} have a unique positive radial normalized ground state for
almost every prescribed mass. For nonlinear Schr\"{o}dinger equations $%
-u^{\prime \prime}+\lambda u=|u|^{p-2}u$ on noncompact metric graphs,
Dovetta, Serra and Tilli \cite{DovettaSerraTilli2020} proved that ground
states with the same mass must have the same Lagrange multiplier, except for
at most countably many masses. For the double-power semilinear elliptic
equations $-\Delta u+\lambda u=g(u)$ with $%
g(u)=u^{q}-u^{p}$, Lewin and Rota\ Nodari\ \cite{LewinRotaNodari2020} showed
the set of masses for which positive radial normalized ground states are not
unique is finite by real analyticity of the mass along the positive radial
solution branch and the behavior of the mass and its derivatives near the
endpoints of the frequency interval.

Real analyticity plays an important role in nonlinear functional analysis,
particularly in the study of bifurcation and the structure of solution sets;
see \cite%
{MR0322615,MR0375019,MR1956130,MR5127448,MR3498876,MR3252901,MR1962054,MR3634031,CarlesGallagher2009}%
. The analytic theory of global bifurcation was pioneered by Dancer \cite%
{MR0322615,MR0375019} and subsequently developed by Buffoni and Toland \cite%
{MR1956130}. Obviously, $|t|^{p-2}t$ is real analytic on $\mathbb{R}$ if $%
p>2 $ is an even integer. For nonlinear Schr\"{o}dinger equations with such
nonlinearities, the real analyticity of solution curves and scattering operators
has been established in \cite{MR3634031} and \cite{CarlesGallagher2009},
respectively. When $p$ is not an even integer, establishing the real
analyticity of solution branches is not straightforward, since the
nonlinearity is not analytic at the origin. To overcome this difficulty,
Dancer \cite{MR1962054} and Ackermann and Dancer \cite{MR3498876} introduced
suitably weighted function spaces. Under their assumptions in \cite%
{MR1962054,MR3498876}, each positive solution lies in the interior of the
positive cone of the weighted space, and the associated superposition
operator is real analytic in a neighborhood of that solution. Dancer \cite%
{MR1962054} developed an abstract theorem for real analytic Fredholm
mappings of index one to prove the existence of nondegenerate positive
solutions for several classes of nonlinear elliptic equations, except
possibly at a discrete set of parameter values. He also showed that the
associated nonlinear operators are real analytic near positive solutions in
suitable weighted spaces. Ackermann and Dancer\ \cite{MR3498876} considered
the Schr\"{o}dinger equation
\begin{equation}
-\Delta u+V(x)u=g(u),\quad u\in H^{1}(\R^{N})\cap L^{\infty }(\R^{N}),
\label{eq:ackermann_dancer}
\end{equation}%
where $V$ is bounded and H\"{o}lder continuous with $\inf_{\R^{N}}V>0$. Under suitable
analyticity and growth assumptions on $g$, they used real analyticity to
establish the local path-connectedness of positive solution sets of %
\eqref{eq:ackermann_dancer}.

For $\lambda >0$, let $u_{\lambda }$ be the unique positive radial
solution of \eqref{eq:1.1} in the energy space
\[
X:=\left\{u\in H^1(\R^N):
\int_{\R^N}u^2|\nabla u|^2\,dx<\infty\right\}.\] Since the positive cone of $H^{1}(\mathbb{R}%
^{N}) $ has empty interior, we cannot apply the analytic implicit function
theorem directly to \eqref{eq:1.1} at $u_{\lambda }$ in $H^{1}(\mathbb{R}%
^{N})$. Inspired by \cite{MR1962054,MR3498876}, we introduce a change of
variables and a rescaling, and prove that the rescaled solutions depend real
analytically on the rescaled parameter in suitable weighted H\"{o}lder
spaces. We use the change of variables $h:\R\rightarrow \R$, given by
\begin{equation}
h(t):=\int_{0}^{t}\sqrt{1+2\tau ^{2}}\,\dd\tau =\frac{1}{2}t\sqrt{1+2t^{2}}+%
\frac{1}{2\sqrt{2}}\ln \!\bigl(\sqrt{2}\,t+\sqrt{1+2t^{2}}\bigr),\ \ t\in \R
\label{eq:h_definition}
\end{equation}%
introduced in \cite{MR2029068,MR1933335}. Clearly, $h$ is odd, strictly
increasing, and real analytic. By \cite[Theorem 2.5.1]{MR1916029}, $%
f:=h^{-1} $ is odd and real analytic. For $\lambda >0$, set $v_{\lambda
}=h(u_{\lambda })$. Then $v_{\lambda }$ solves
\begin{equation}
-\Delta v+\lambda f(v)f^{\prime}(v)=f(v)^{p-1}f^{\prime}(v).
\label{eq:intro_dual_semilinear}
\end{equation}%
We introduce the rescaling
\begin{equation}
\mu =\lambda ^{-1},\quad V_{\mu }(y)=v_{\mu ^{-1}}(\sqrt{\mu }\,y).
\label{eq:intro_rescaling}
\end{equation}%
Then $V_{\mu }$ solves
\begin{equation}
-\Delta V+f(V)f^{\prime}(V)=\mu f(V)^{p-1}f^{\prime}(V).  \label{eq:intro_dual_rescaled}
\end{equation}%
Fix $\alpha \in (0,1)$ and $0<\gamma <\min \{1,p-2\}$, and define
\begin{equation}
\begin{aligned} X_\gamma&=\{u\in C^{2,\alpha}_{rad}(\mathbb R^N):
e^{\gamma\langle x\rangle}u\in C^{2,\alpha}(\mathbb R^N)\},\\
Y_\gamma&=\{u\in C^{0,\alpha}_{rad}(\mathbb R^N): e^{\gamma\langle
x\rangle}u\in C^{0,\alpha}(\mathbb R^N)\}, \end{aligned}
\label{eq:intro_weighted_spaces}
\end{equation}%
and
\begin{equation}
Z_{\gamma }=\mathbb{R}\oplus X_{\gamma },  \label{eq:intro_extended_space}
\end{equation}%
where $\langle x\rangle =(1+|x|^{2})^{1/2}$ and the norms are defined in %
\eqref{eq:weighted_norms}.

Next we show that $V_\mu$ depends real analytically on $\mu$.

\begin{theorem}
\label{thm:intro_profiles_v4} Let $N\geq 2$ and $2<p<2\cdot 2^{\ast }$. The
map $\mu \mapsto V_{\mu }$ is real analytic from $(0,\infty )$ into $%
X_{\gamma }$. Moreover, for each $\mu _{0}>0$, there are an open interval $%
I_{0}\ni \mu _{0}$ and a real analytic map $W:I_{0}\rightarrow Z_{\gamma }$
such that
\begin{equation}
V_{\mu }=V_{\mu _{0}}(1+W(\mu )).  \label{eq:intro_ratio}
\end{equation}
\end{theorem}

\begin{remark}
\begin{itemize}
\item[$(i)$] Note that by Lemma \ref{prop:app2_reference_profile}, the
functions $v_{\lambda }$ and $V_{\mu }$ satisfy
\begin{equation}
v_{\lambda }(\rho )\sim C_{\lambda }\rho ^{-(N-1)/2}e^{-\sqrt{\lambda }%
\,\rho },\quad V_{\mu }(\rho )\sim \widetilde{C}_{\mu }\rho
^{-(N-1)/2}e^{-\rho },\quad \text{as}\ \rho \rightarrow \infty ,
\label{eq:intro_profile_asymptotics}
\end{equation}%
for some $C_{\lambda },\widetilde{C}_{\mu }>0$. The definitions of $%
X_{\gamma }$ and $Y_{\gamma }$ are motivated by the exponential decay of $%
V_{\mu }$, whose rate is independent of $\mu $. For $0<\gamma <\min
\{1,p-2\} $, the weighted functions $e^{\gamma \langle x\rangle }V_{\mu }$
and $e^{\gamma \langle x\rangle }V_{\mu }^{p-2}$ tend to zero at infinity.
Lemmas\ \ref{lem:app2_weighted_profile} and\ \ref{lem:app2_weighted_coeffs}
show that $V_{\mu }\in X_{\gamma }$ and $V_{\mu }^{p-2}\in Y_{\gamma }$ for
any $\mu >0$.

\item[$(ii)$] We now compare our weighted spaces with those in \cite%
{MR3498876,MR1962054}. Unlike weighted spaces defined in terms of prescribed
asymptotic profiles in \cite{MR3498876,MR1962054}, our approach uses the
exact positive solution $V_{\mu _{0}}$ as a reference profile. The estimate %
\eqref{eq:app2_global_quotient_Z_bound} controls both the limiting constant
and the weighted $C^{2,\alpha }$ norm of the remainder, and is the key step
in establishing the isomorphism $L_{0}:Z_{\gamma }\rightarrow Y_{\gamma }$
in Proposition\ \ref{prop:weighted_inverse_rescaled}. The analytic implicit
function theorem then gives a local real analytic map $\mu \mapsto W(\mu )$
into $Z_{\gamma }$. Thus we establish a more precise description of the
analytic solution branch than the ones in \cite{MR3498876,MR1962054}.

\item[$(iii)$] For fixed $\mu _{0}>0$, we use the change of variables $%
V=V_{\mu _{0}}(1+W)$ in \eqref{eq:intro_dual_rescaled} and look for $W$ in $%
Z_{\gamma }$. If $W$ is sufficiently small in $Z_{\gamma }$, then $1+W$ is
bounded away from zero on $\mathbb{R}^{N}$. By Lemma\ \ref%
{lem:app2_weighted_nemytskii}\ $(iii)$, the map $W\mapsto (1+W)^{p-1}$ is
real analytic near zero in $Z_{\gamma }$. This argument overcomes the
difficulty caused by the non-analyticity of $t\mapsto |t|^{p-2}t$ at zero
when $p-1$ is not an odd integer.
\end{itemize}
\end{remark}

With the previous result in hand, we prove a general result about the set
of masses for which positive normalized solutions with the same energy are
unique up to translations. Let $I\subset \R$ be an open interval and let $%
Q,E:I\rightarrow \R$. Set
\begin{equation*}
\mathcal{M}:=Q(I)
\end{equation*}%
and define
\begin{equation*}
\mathcal{N}:=\bigl\{c\in \mathcal{M}:\exists \lambda _{1},\lambda _{2}\in
I,\lambda _{1}\neq \lambda _{2},Q(\lambda _{1})=Q(\lambda _{2})=c,E(\lambda
_{1})=E(\lambda _{2})\bigr\}.
\end{equation*}%
We introduce the following assumptions.

\begin{itemize}
\item[$(A_1)$] $Q$ and $E$ are real analytic on $I$, and $Q$ is nonconstant
on $I$.

\item[$(A_2)$] $E^{\prime }(\lambda)=-\lambda Q^{\prime }(\lambda)$ for $%
\lambda\in I$.

\item[$(A_3)$] For any compact set $K\subset\mathcal{M}$, $%
Q^{-1}(K)=\{\lambda\in I:\ Q(\lambda)\in K\}$ is compact in $I$.
\end{itemize}

\begin{theorem}
\label{thm:strong} Assume that $(A_1)$ and $(A_2)$ hold. Then the set $%
\mathcal{N}$ is at most countable. If, in addition, $(A_3)$ holds, then $%
\mathcal{N}$ is discrete in $\mathcal{M}$.
\end{theorem}

\begin{remark}
In applications to normalized solutions, let $I=(0,\infty )$ and $Q(\lambda
),E(\lambda )$ denote half the mass and the constrained energy of the
solution, respectively. Under $(A_{1})-(A_{3})$, there are only finitely
many points of $\mathcal{N}$ in each compact subset of $\mathcal{M}$. If we
can furthermore show that $Q$ is strictly monotone near both endpoints of $I$%
, then there are only finitely many points in $\mathcal{N}$ as in \cite%
{LewinRotaNodari2020}.
\end{remark}

We now apply Theorems \ref{thm:intro_profiles_v4}\ and \ref{thm:strong} to %
\eqref{eq:1.1}. We introduce the constrained energy functional
\begin{equation}
J(u):=\frac{1}{2}\int_{\R^{N}}|\nabla u|^{2}\,dx+\int_{\R^{N}}u^{2}|\nabla
u|^{2}\,dx-\frac{1}{p}\int_{\R^{N}}|u|^{p}\,dx,  \label{eq:ql_energy}
\end{equation}%
defined on $X$.
Let $I=(0,\infty )$ and
\begin{equation*}
Q(\lambda )=\frac{1}{2}\int_{\R^{N}}u_{\lambda }^{2}\,\dd x,\quad E(\lambda
)=J(u_{\lambda }).
\end{equation*}%
We use the same notation as in Theorem\ \ref{thm:strong} for $\mathcal{M}$
and $\mathcal{N}$. In the following, we prove that $Q$ and $E$ are real
analytic on $I$ and study the uniqueness of normalized solutions. If $N=2$ and $2<p<\infty$, then \eqref{eq:1.1} with $\lambda=0$
has only the trivial solution in $X$ by \cite[Lemma~2.1]{MR3369266}. For $N\ge 3$
 and $2^{\ast }<p<2\cdot 2^{\ast }$, from
\cite[Theorem 1.1]{AdachiWatanabe2016} we see that $u_{0}\in D^{1,2}(\mathbb{%
R}^{N})$ is the unique positive radial solution of \eqref{eq:1.1} with $\lambda =0$.  Moreover, it
follows from \cite[Lemmas 2.3 and 2.4]{MR3369266} that $u_{0}\in L^{2}(%
\mathbb{R}^{N})$ if $N\geq 5$ and $u_{0}\notin L^{2}(\mathbb{R}^{N})$ if $%
N=3,4$. Therefore, we restrict the following result to \(2\leq N\leq4\).

\begin{theorem}
\label{thm:exceptional_masses} Let $2 \le N\le 4$ and $2<p<4+\frac{4}{N}$.
Then $\mathcal{N}$ is discrete in $(0,\infty)$.
\end{theorem}

\begin{remark}

\begin{itemize}
\item[$(i)$] It may be worthwhile to mention that for $4+\frac{4}{N}\leq
p<2\cdot 2^{\ast }$ following the argument of\ \cite[Proposition 4.6]%
{MR5014262} and using the fact that the linearized operator has exactly one
negative eigenvalue, we can prove that $Q^{\prime }(\lambda )<0$ for any $%
\lambda >0$, which implies that $\mathcal{N}=\varnothing $. The proof is
given in the appendix.

\item[$(ii)$] Combining the results of Section \ref{sec:app_quasilinear}
with those of \cite{MR2646070,MR5014262,MR3369266,LiZou2023}, we obtain
further information on the range $\mathcal{M}$ of the mass function for $%
2<p<2\cdot 2^{\ast }$. We do not pursue the characterization of $\mathcal{M}$
further.
\end{itemize}
\end{remark}

The orbital stability of standing waves for quasilinear Schr\"{o}dinger
equations has been studied by Colin, Jeanjean and Squassina \cite{MR2646070}%
. Under suitable regularity assumptions on the nonlinearity and the initial
data, they proved that if the minimum energy at a prescribed mass is
negative, then the set of global minimizers at that mass is orbitally
stable. Subsequently, Jeanjean, Luo and Wang \cite{MR3369266} established
the existence of two types of normalized solutions, namely local minimizers
and mountain pass critical points of the energy functional. They conjectured
that the standing waves associated with local minimizers are still orbitally
stable, whereas those associated with mountain pass solutions are orbitally
unstable.

As a further application of the real analyticity established in Theorem \ref
{thm:intro_profiles_v4}, we investigate the strong orbital stability of the
standing waves associated with local minimizers of $J$ under the mass
constraint and give a partial answer to this open problem for spatial dimensions $N=3,4$ and $p=4\in (2+\frac{4}{N},4+4/N)$. 

We denote by $X_{\mathbb{C}}$ the complex energy space for %
\eqref{eq:intro_time_dependent}, namely
\begin{equation*}
X_{\mathbb{C}}:=\{z\in H^{1}(\R^{N};\mathbb{C}):\nabla |z|^{2}\in L^{2}(\R%
^{N})\},
\end{equation*}%
with the metric
\begin{equation*}
d_{X}(z,w):=\Vert z-w\Vert _{H^{1}(\R^{N});\mathbb{C}}+\bigl|\nabla |z|^{2}-\nabla
|w|^{2}\bigr|_{2}.
\end{equation*}%
We extend the energy in \eqref{eq:ql_energy} to $X_{\mathbb{C}}$ by setting
\begin{equation*}
J(z)=\frac{1}{2}\int_{\R^{N}}|\nabla z|^{2}\,dx+\frac{1}{4}\int_{\R^{N}}%
\bigl|\nabla |z|^{2}\bigr|^{2}\,dx-\frac{1}{4}\int_{\R^{N}}|z|^{4}\,dx.
\end{equation*}%
Let $s_{0}=2[N/2]+2$, where $[N/2]$ denotes the greatest integer less than
or equal to $N/2$. It follows from \cite[Theorem 1.1]{MR2646070} that, for
each $\phi _{0}\in H^{s_{0}+2}(\R^{N};\mathbb{C})$, there exist a time $%
T=T(\phi _{0})>0$ and a unique solution to \eqref{eq:intro_time_dependent}
with $\phi (0)=\phi _{0}$ satisfying
\begin{equation*}
\phi \in L^{\infty }([0,T),H^{s_{0}+2}(\R^{N};\mathbb{C}))\cap
C([0,T),H^{s_{0}}(\R^{N};\mathbb{C}))
\end{equation*}%
and
\begin{equation*}
|\phi (t)|_{2}=|\phi _{0}|_{2},\quad J(\phi (t))=J(\phi _{0})
\end{equation*}%
for all $t\in \lbrack 0,T)$. This implies $\phi (t)\in X_{\mathbb{C}}$ for $%
t\in \lbrack 0,T)$. Let $u$ be a local minimizer of $J$ on $S_{c}$ with
respect to $d_{X}$ where $S_{c}=\{u\in X_{\mathbb{C}}:|u|_{2}^{2}=2c>0\}$. The
orbit of $u$ is defined as
\begin{equation*}
\mathcal{G}_{u}:=\bigl\{e^{i\theta }u(\cdot -y):\theta \in \R,\ y\in \R^{N}%
\bigr\}.
\end{equation*}%
If for every $\varepsilon >0$, there exists $\delta >0$ such that for any $%
\phi _{0}\in H^{s_{0}+2}(\R^{N};\mathbb{C})$ satisfying
\begin{equation*}
\inf_{\theta \in \R,\,y\in \R^{N}}d_{X}\bigl(\phi _{0},e^{i\theta }u(\cdot
-y)\bigr)<\delta
\end{equation*}%
the solution $\phi $ of \eqref{eq:intro_time_dependent} with initial
condition $\phi _{0}$ satisfies
\begin{equation*}
\sup_{0\leq t<T(\phi _{0})}\inf_{\theta \in \R,\,y\in \R^{N}}d_{X}\bigl(\phi
(t),e^{i\theta }u(\cdot -y)\bigr)<\varepsilon ,
\end{equation*}%
then we say that $\mathcal{G}_{u}$ is orbitally stable. To apply the local well-posedness result and the
conservation laws established in \cite[Theorem 1.1]{MR2646070}, we take $p=4$
here.

\begin{theorem}
\label{thm:ql_orbital_stability} Let $2\leq N\leq 4$ and $p=4$. Let $u$ be a
real-valued local minimizer of $J$ on $S_{c}$ with respect to $d_{X}$. Then $%
\mathcal{G}_{u}$ is orbitally stable.
\end{theorem}

\begin{remark}
The key ingredient in the proof of Theorem \ref{thm:ql_orbital_stability} is
that the real analyticity and nonconstancy of the mass function $Q$ imply
that, for each prescribed mass $c>0$, the zeros of $Q(\lambda )-c$ are
isolated in $(0,\infty )$. Combined with the uniqueness of positive radial 
solutions for each fixed $\lambda >0$ and a local compactness argument, this
allows us to establish the strong orbital stability of constrained local
minimizers without requiring the uniqueness of normalized solutions.
\end{remark}

The paper is organized as follows. In Section\ \ref{sec:preliminaries}, we
establish basic properties of the weighted spaces and prove the real
analyticity of the Nemytskii operators. In Section\ \ref{sec:ql_branch},
Theorem\ \ref{thm:intro_profiles_v4} is proved by applying the analytic
implicit function theorem to the nonlinear map $\mathcal{F}$ defined in
Lemma\ \ref{prop:analytic_rescaled_map}. In Section\ \ref%
{sec:generic_uniqueness}, we prove Theorem\ \ref{thm:strong}. The proof is
based on the analytic inverse branches of $Q$ and the strict monotonicity of
the corresponding energy differences.  Theorems \ref{thm:exceptional_masses}
and\ \ref{thm:ql_orbital_stability} are proved in Sections\ \ref%
{sec:app_quasilinear} and\ \ref{sec:ql_orbital_stability}, respectively.

Throughout this paper, we denote by $C^{k}(\mathbb{R}^{N})$ the space of $k$%
-times continuously differentiable functions on $\mathbb{R}^{N}$, and we do
not require boundedness of the functions and their derivatives. For a domain
$\Omega \subset \R^{N}$ and $k\in \mathbb{N} \cup \{0\}$, the H\"{o}lder seminorm and
norm are defined by
\begin{equation*}
\lbrack u]_{C^{0,\alpha }(\Omega )}:=\sup_{x,y\in \Omega ,x\neq y}\frac{%
|u(x)-u(y)|}{|x-y|^{\alpha }},
\end{equation*}%
and
\begin{equation*}
\Vert u\Vert _{C^{k,\alpha }(\Omega )}:=\sum_{|\beta |\leq k}\Vert D^{\beta
}u\Vert _{L^{\infty }(\Omega )}+\sum_{|\beta |=k}[D^{\beta }u]_{C^{0,\alpha
}(\Omega )}.
\end{equation*}%
The global H\"{o}lder space is defined by
\begin{equation*}
C^{k,\alpha }(\R^{N}):=\bigl\{u\in C^{k}(\R^{N}):\Vert u\Vert _{C^{k,\alpha
}(\R^{N})}<\infty \bigr\}.
\end{equation*}%
The corresponding local H\"{o}lder space is defined by
\begin{equation*}
C_{\mathrm{loc}}^{k,\alpha }(\R^{N}):=\bigl\{u\in C^{k}(\R^{N}):u|_{\Omega
}\in C^{k,\alpha }(\Omega )\text{ for any bounded open subset }\Omega
\subset \R^{N}\bigr\}.
\end{equation*}%
For any function space $S$ on $\R^{N}$, let $S_{rad}$ denote the subspace of
$S$ consisting of radial functions. For radial functions, we use the same
notation for the functions defined on $\mathbb{R}^{N}$ and $(0,\infty )$.
For $1\leq p\leq \infty $, the usual norm in $L^{p}(\R^{N})$ is denoted by $%
|u|_{p}$. We denote by $\lceil R\rceil$ the smallest integer greater than or equal to $R
$. We denote the positive part of $a$ by $a_{+}:=\max \{a,0\}$. $C$ denotes
a positive constant whose value may vary from line to line.

\section{Preliminaries}\label{sec:preliminaries}
Recall that $h$ is given by \eqref{eq:h_definition}. Differentiating
\(h(f(t))=t\), we obtain
\begin{equation}\label{eq:f_derivative}
f'(t)=\frac{1}{\sqrt{1+2f(t)^2}},
\ \ \text{for}\ t\in\R,
\ \
f(0)=0.
\end{equation}

Set
\begin{equation}\label{eq:app2_AB_definition}
A(t):=
\begin{cases}
\displaystyle
\left(\frac{f(t)}{t}\right)^{p-1}f'(t),
& t\neq0,\\
1,
& t=0,
\end{cases}
\ \
B(t):=
\begin{cases}
\displaystyle
\frac{f(t)f'(t)}{t},
& t\neq0,\\
1,
& t=0.
\end{cases}
\end{equation}
We first establish the real analyticity of \(A\) and \(B\).

\begin{lemma}\label{lem:app2_AB_analytic}
The following conclusions hold.
\begin{itemize}
\item[$(i)$] \(A\) and \(B\) are even and real analytic
on \(\R\).

\item[$(ii)$] As \(t\to0\), $
A(t)=1+O(t^2),$ $
B(t)=1+O(t^2),$ $
A'(t)=O(t),$ and $B'(t)=O(t).$
\end{itemize}
\end{lemma}

\begin{proof}
Since \(f\) is odd and real analytic, there exist \(R>0\) and \(a_{2m+1}\in\R\) such that
\[
f(t)=\sum_{m=0}^{\infty} a_{2m+1} t^{2m+1}
\ \ \text{for} \ |t|<R
\]
with \(a_1=f'(0)=1\), and 
\[
\frac{f(t)}{t}
=
\sum_{m=0}^{\infty} a_{2m+1} t^{2m}
=
1+\sum_{m=1}^{\infty} a_{2m+1} t^{2m},\ \ \text{for} \ 0<|t|<R.
\]
Moreover, since both \(f\) and \(1/t\) are real analytic on
\(\mathbb R\setminus\{0\}\), \(f(t)/t\) is real analytic
on \(\mathbb R\setminus\{0\}\) by \cite[Proposition 2.2.2]{MR1916029}.
Thus \(f(t)/t\) extends to a real-analytic function on $\mathbb{R}$ with value \(1\) at the origin. 

It follows from \eqref{eq:f_derivative} that $f(t)/t>0$ for $|t|>0$. Combining this with the fact that \(s^{p-1}\) is real analytic on \((0,\infty)\), we deduce that $(f(t)/t)^{p-1}$ extends to a real-analytic function on $\mathbb{R}$ with value \(1\) at the origin by \cite[Proposition 1.4.2]{MR1916029}. Noting that \(f'\) is even and real
analytic, we conclude that $(i)$ holds.

Since \(A\) and \(B\) are even and real analytic with
\(A(0)=B(0)=1\), the Taylor expansions at the origin yield
 \((ii)\).
\end{proof}

Define the weight function
\[
w_\gamma(x):=e^{\gamma\langle x\rangle}.
\]
We equip the spaces \(X_\gamma\), \(Y_\gamma\), and \(Z_\gamma\)
introduced in \eqref{eq:intro_weighted_spaces} and
\eqref{eq:intro_extended_space} with the norms
\begin{equation}\label{eq:weighted_norms}
    \begin{aligned}
\|u\|_{X_\gamma}
&:=\|w_\gamma u\|_{C^{2,\alpha}(\R^N)},\\
\|\zeta\|_{Y_\gamma}
&:=\|w_\gamma \zeta\|_{C^{0,\alpha}(\R^N)},\\
\|c+\phi\|_{Z_\gamma}
&:=|c|+\|\phi\|_{X_\gamma}.
\end{aligned}
\end{equation}
Next we shall prove some properties of these weighted H\"older spaces.

\begin{lemma}
\label{lem:app2_weighted_basic_structure}
The following conclusions hold.
\begin{itemize}
\item[$(i)$] For any multi-index \(\beta\) with \(|\beta|\le2\), there exists $C_{\beta}>0$ such that
\[
    |D^\beta u(x)|\le C_\beta w_\gamma(x)^{-1}\|u\|_{X_\gamma},\ \ x\in\mathbb{R}^N, \ \  u\in X_\gamma,
\]
and
\[|\zeta(x)|\le w_\gamma(x)^{-1}\|\zeta\|_{Y_\gamma},\ \  x\in\mathbb{R}^N, \ \  \zeta\in Y_\gamma.
\]
\item[$(ii)$] For \(u\in X_\gamma\) and \(\zeta\in Y_\gamma\),
\[
\|u\|_{C^{2,\alpha}(\R^N)}
\le C\|u\|_{X_\gamma},
\ \
\|\zeta\|_{C^{0,\alpha}(\R^N)}
\le C\|\zeta\|_{Y_\gamma}.
\]

\item[$(iii)$] Pointwise multiplication induces continuous bilinear maps
\[
\begin{aligned}
X_\gamma\times X_\gamma&\to X_\gamma,
&\ \ Z_\gamma\times Z_\gamma&\to Z_\gamma,\\
Z_\gamma\times X_\gamma&\to X_\gamma,
&\ \ Z_\gamma\times Y_\gamma&\to Y_\gamma.
\end{aligned}
\]
\end{itemize}
\end{lemma}

\begin{proof}
According to the definition of $w_{\gamma}$, the chain rule yields that for any multi-index \(\beta\) with \(|\beta|\le2\), there exists $C_{\beta}>0$ such that $|D^\beta (w_\gamma(x)^{-1})|\le C_\beta w_\gamma(x)^{-1}.
$
Note that
\[
\begin{aligned}
|D^\beta u(x)|
&=
\left|
\sum_{\beta_1+\beta_2=\beta}
\binom{\beta}{\beta_1}
D^{\beta_1}(w_\gamma^{-1})(x)D^{\beta_2}(w_\gamma u)(x)
\right|\\
&\le
C_\beta w_\gamma(x)^{-1}\|w_\gamma u\|_{C^2(\R^N)}
\le
C_\beta w_\gamma(x)^{-1}\|u\|_{X_\gamma}.
\end{aligned}
\]
Similarly, 
\[
|\zeta(x)|
=w_\gamma(x)^{-1}|(w_\gamma \zeta)(x)|
\le w_\gamma(x)^{-1}\|w_\gamma \zeta\|_{L^{\infty}(\R^N)}
\le w_\gamma(x)^{-1}\|\zeta\|_{Y_\gamma}.
\]
This proves $(i)$.

It follows from \cite[Proposition 1.2.4]{MR3588287} and Leibniz's rule that 
\begin{equation}\label{eq:Xgamma_C2alpha_estimate}
    \|u\|_{C^{2,\alpha}}
    =\|w_\gamma^{-1}(w_\gamma u)\|_{C^{2,\alpha}}
    \le C\|w_\gamma^{-1}\|_{C^{2,\alpha}}
       \|w_\gamma u\|_{C^{2,\alpha}}
    \le C\|u\|_{X_\gamma}.
\end{equation}
The same argument with
\(C^{0,\alpha}\) yields
$\|\zeta\|_{C^{0,\alpha}}\le C\|\zeta\|_{Y_\gamma}$ for $ \zeta\in Y_\gamma.$ This proves $(ii)$.

For \(u,v\in X_\gamma\),
\(w_\gamma(uv)=(w_\gamma u)v\). Arguing as in the proof of  \eqref{eq:Xgamma_C2alpha_estimate}, we obtain
\[
    \|uv\|_{X_\gamma}
    \le C\|w_\gamma u\|_{C^{2,\alpha}}\|v\|_{C^{2,\alpha}}
    \le C\|u\|_{X_\gamma}\|v\|_{X_\gamma}.
\] If \(W_j=c_j+\phi_j\in Z_\gamma\), $j=1,2$, then
$W_1W_2=c_1c_2+(c_1\phi_2+c_2\phi_1+\phi_1\phi_2),$  
which implies that 
$\|W_1W_2\|_{Z_{\gamma}}\le C\|W_1\|_{Z_{\gamma}}\|W_2\|_{Z_{\gamma}}.$

For \(W=c+\phi\in Z_\gamma\) and
\(\zeta\in Y_\gamma\), $w_\gamma(W\zeta)=c(w_\gamma \zeta)+(w_\gamma \zeta)\phi.$
Together with
\(\phi\in X_\gamma\hookrightarrow C^{0,\alpha}\), this yields $
    \|W\zeta\|_{Y_\gamma}
    \le C(|c|+\|\phi\|_{X_\gamma})\|\zeta\|_{Y_\gamma}.$ 
We conclude that $(iii)$ holds.
\end{proof}

We next establish equivalent norms on \(X_\gamma\) and \(Y_\gamma\). Let 
\begin{equation}\label{eq:app2_annuli_definition}
A_0:=B_3, \ \ A_k:=\{x\in\R^N:k<|x|<k+1\} \ \ \text{for} \ k\in \mathbb{N}, \ k\ge2.
\end{equation}
Define \[
    \|u\|_{X_{\gamma,*}}
    :=
    \|u\|_{C^{2,\alpha}(B_3)}
    +
    \sup_{k\ge2}e^{\gamma k}\|u\|_{C^{2,\alpha}(A_k)},
\]
and
\[
    \|\zeta\|_{Y_{\gamma,*}}
    :=
    \|\zeta\|_{C^{0,\alpha}(B_3)}
    +
    \sup_{k\ge2}e^{\gamma k}\|\zeta\|_{C^{0,\alpha}(A_k)}.
\] 

\begin{lemma}
\label{lem:app2_weighted_norm_equiv}
For \(u\in C^{2,\alpha}_{rad}(\R^N)\) and \(\zeta\in C^{0,\alpha}_{rad}(\R^N)\), there exists
\(C_*\ge1\), depending only on \(N,\alpha,\gamma\), such that
\[
    C_*^{-1}\|u\|_{X_{\gamma,*}}
    \le
    \|u\|_{X_\gamma}
    \le
    C_*\|u\|_{X_{\gamma,*}},
\]
and
\[
    C_*^{-1}\|\zeta\|_{Y_{\gamma,*}}
    \le
    \|\zeta\|_{Y_\gamma}
    \le
    C_*\|\zeta\|_{Y_{\gamma,*}}.
\]
\end{lemma}

\begin{proof}
We prove the norm equivalence for \(X_\gamma\) only, since the argument for \(Y_\gamma\) is analogous. We divide the proof into several steps.

{\em Step 1.} Let \(f\in C^{2,\alpha}(\R^N)\). Since \(D^\beta f\) is continuous on \(\overline A_k\) and
\(A_k\) is dense in \(\overline A_k\) for any multi-index $\beta$ with \(|\beta|\le 2\), 
\begin{equation}\label{eq:Ak_closure_supremum}
    \sup_{A_k}|D^\beta f(x)|
    =
    \sup_{\overline A_k}|D^\beta f(x)|.
\end{equation}
Fix $\beta$ with \(|\beta|=2\). Let \(x,y\in\overline A_k\) with \(x\ne y\). Then
there exist sequences \(\{x_n\}, \{y_n\}\subset A_k\) such that $
    x_n\to x$, and $y_n\to y.$
Since \(x\ne y\), we have \(x_n\ne y_n\) for all sufficiently
large \(n\).
Hence, by the continuity of \(D^\beta f\),
\[
    \frac{|D^\beta f(x)-D^\beta f(y)|}{|x-y|^\alpha}
    =
    \lim_{n\to\infty}
    \frac{|D^\beta f(x_n)-D^\beta f(y_n)|}{|x_n-y_n|^\alpha}
    \le
    [D^\beta f]_{C^{0,\alpha}(A_k)}.
\]
Taking the supremum over $x \neq y$ gives $
    [D^\beta f]_{C^{0,\alpha}(\overline A_k)}
    \le
    [D^\beta f]_{C^{0,\alpha}(A_k)}.$ 
The reverse inequality follows immediately from \(A_k\subset\overline A_k\). Combining this with \eqref{eq:Ak_closure_supremum} yields $
    \|f\|_{C^{2,\alpha}(A_k)}
    =
    \|f\|_{C^{2,\alpha}(\overline A_k)}.$
We can argue in the same way with \(B_3\) and \(\overline{B}_3\).

{\em Step 2.} Fix $\varepsilon\in(0,\frac{1}{2})$ and choose \(\eta\in C^\infty(\R)\) such that
\[
0\le \eta\le 1,
\  \
\eta(t)=0 \ \text{for} \ t\le \varepsilon,
\  \
\eta(t)=1 \ \text{for} \ t\ge 1-\varepsilon.
\]
Define 
$$\chi_0(x):=1-\eta(|x|-2) \ \text{and} \ \chi_k(x):=\eta(|x|-k)-\eta(|x|-(k+1)) \ \text{for} \ k\ge 2.$$
For \(k\ge2\), set
\[
E_k:=\{x\in\R^N:k<|x|<k+2\}.
\]
Then
\begin{equation}\label{eq:new_cutoff_supports}
\chi_0\in C_c^\infty(B_3),
\  \
\chi_k\in C_c^\infty(E_k),
\end{equation}
and
\begin{equation}\label{eq:new_partition_of_unity}
\chi_0(x)+\sum_{k\ge2}\chi_k(x)\equiv 1 \quad\text{on } \R^N.
\end{equation}

{\em Step 3.} Set $F=w_{\gamma}u$. We claim that
\begin{equation}\label{eq:new_localization_forward}
\|F\|_{C^{2,\alpha}(\R^N)}
\le
C\Bigl(
\|\chi_0F\|_{C^{2,\alpha}(\R^N)}
+
\sup_{k\ge2}\|\chi_kF\|_{C^{2,\alpha}(\R^N)}
\Bigr).
\end{equation}
By \eqref{eq:new_partition_of_unity}, one has $
F=\chi_0F+\sum_{k\ge2}\chi_kF.$
Hence,
for any multi-index \(\beta\) with \(|\beta|\le2\),
\[
D^\beta F(x)
=D^\beta(\chi_0F)(x)+\sum_{k\ge2}D^\beta(\chi_kF)(x).
\]
By \eqref{eq:new_cutoff_supports}, any point of \(\R^N\) belongs to at most two 
supports of functions in \(\{\chi_0\}\cup\{\chi_k\}_{k\ge2}\), which implies that
\[
|D^\beta F|_\infty
\le
2\sup\Bigl\{
\|\chi_0F\|_{C^{2,\alpha}(\R^N)},
\ \sup_{k\ge2}\|\chi_kF\|_{C^{2,\alpha}(\R^N)}
\Bigr\}.
\]
Summing over all multi-indices \(\beta\) with \(|\beta|\le2\), we obtain
\begin{equation}\label{eq:new_localization_C2}
\|F\|_{C^2(\R^N)}
\le
C\Bigl(
\|\chi_0F\|_{C^{2,\alpha}(\R^N)}
+
\sup_{k\ge2}\|\chi_kF\|_{C^{2,\alpha}(\R^N)}
\Bigr).
\end{equation}

Fix a multi-index \(\beta\) with \(|\beta|=2\), and let \(x,y\in\R^N\) with $x\neq y$. By \eqref{eq:new_cutoff_supports}, at most four functions in
\(\{\chi_0\}\cup\{\chi_k\}_{k\ge2}\) have supports containing \(x\) or \(y\).
Therefore,
\[
|D^\beta F(x)-D^\beta F(y)|
\le
4\sup\Bigl\{
[D^\beta(\chi_0F)]_{C^{0,\alpha}(\R^N)},
\ \sup_{k\ge2}[D^\beta(\chi_kF)]_{C^{0,\alpha}(\R^N)}
\Bigr\}|x-y|^\alpha.
\]
Taking the supremum over all distinct \(x,y\in\R^N\), we obtain
\begin{equation}\label{eq:new_localization_holder}
[D^\beta F]_{C^{0,\alpha}(\R^N)}
\le
C\Bigl(
\|\chi_0F\|_{C^{2,\alpha}(\R^N)}
+
\sup_{k\ge2}\|\chi_kF\|_{C^{2,\alpha}(\R^N)}
\Bigr).
\end{equation}
Combining \eqref{eq:new_localization_C2} and \eqref{eq:new_localization_holder} proves
\eqref{eq:new_localization_forward}.

{\em Step 4.} We now prove $
\|u\|_{X_\gamma}  \le C\|u\|_{X_{\gamma,*}}.$
By \cite[Proposition 1.2.4]{MR3588287} and Leibniz's rule, we obtain 
\begin{equation}\label{eq:new_chi0_local_product}
\|\chi_0F\|_{C^{2,\alpha}(B_3)}
\le C\|\chi_0 w_{\gamma}\|_{C^{2,\alpha}(B_3)}
       \|u\|_{C^{2,\alpha}(B_3)}\le C\|u\|_{C^{2,\alpha}(B_3)}.
\end{equation}
By the definitions of \(\chi_0\) and $w_{\gamma}$, $\operatorname{supp} (\chi_0 F) \subset \overline{B}_{3-\varepsilon}.$
Fix \(\beta\) with \(|\beta|=2\). If \(x\in B_3\) and \(y\notin B_3\), then 
\[
\sup_{x\in B_3, y\notin B_3}
\frac{|D^\beta(\chi_0F)(x)-D^\beta(\chi_0F)(y)|}{|x-y|^\alpha}
\le\varepsilon^{-\alpha}
\|D^\beta(\chi_0F)\|_{L^\infty(B_3)}\le C \|u\|_{C^{2,\alpha}(B_3)}.
\]
If $x,y \in \mathbb{R}^N\backslash B_{3-\varepsilon}$, then $D^\beta(\chi_0F)(x)=D^\beta(\chi_0F)(y)=0.$ 
We conclude that
\begin{equation*}
\bigl[D^\beta(\chi_0F)\bigr]_{C^{0,\alpha}(\R^N)}\le [D^\beta(\chi_0F)]_{C^{0,\alpha}(B_3)}+\varepsilon^{-\alpha}
\|D^\beta(\chi_0F)\|_{L^\infty(B_3)}.
\end{equation*}
Combining this with \eqref{eq:new_chi0_local_product}, we obtain 
\begin{equation}\label{eq:new_chi0_global_estimate}
\|\chi_0F\|_{C^{2,\alpha}(\R^N)}
\le(1+\varepsilon^{-\alpha})
       \|\chi_0F\|_{C^{2,\alpha}(B_3)}\le C\|u\|_{C^{2,\alpha}(B_3)}.
\end{equation}

For \(k\ge2\), the definitions of \(w_\gamma\) and \(\chi_k\) imply
\[
\|\chi_k w_\gamma\|_{C^{2,\alpha}(E_k)}
\le C e^{\gamma k}\ \text{and} \
\operatorname{dist}\bigl(\operatorname{supp}\chi_k,
\R^N\setminus E_k\bigr)\ge\varepsilon.
\]
The same argument as in the proof of \eqref{eq:new_chi0_global_estimate} yields 
\begin{equation}\label{eq:new_local_piece_estimate}
\|\chi_kF\|_{C^{2,\alpha}(\R^N)}
\le (1+\varepsilon^{-\alpha})
\|\chi_kF\|_{C^{2,\alpha}(E_k)}\le Ce^{\gamma k}\|u\|_{C^{2,\alpha}(E_k)},
\end{equation}
where \(C\) is independent of \(k\).

For \(k\ge2\), we have $
\overline E_k=\overline A_k\cup\overline A_{k+1}.$
From \eqref{eq:Ak_closure_supremum} we have $
\|u\|_{C^2(E_k)}
\le
\|u\|_{C^2(A_k)}+\|u\|_{C^2(A_{k+1})}.$

Fix \(\beta\) with \(|\beta|=2\). Let \(x,y\in E_k\) with \(x\ne y\). If both points belong to
\(\overline A_j\), \(j\in\{k,k+1\}\), then
\begin{equation}\label{eq:new_holder_same_annulus}
|D^\beta u(x)-D^\beta u(y)|
\le
[D^\beta u]_{C^{0,\alpha}(A_j)}|x-y|^\alpha.
\end{equation}
If the two points belong to different annuli, we use the triangle inequality
with a point \(z\in\partial B_{k+1}\) on the line segment joining
\(x\) and \(y\):
\begin{equation*}
\begin{aligned}
|D^\beta u(x)-D^\beta u(y)|
&\le |D^\beta u(x)-D^\beta u(z)|
   +|D^\beta u(z)-D^\beta u(y)|\\
&\le
\left(
[D^\beta u]_{C^{0,\alpha}(A_k)}
+[D^\beta u]_{C^{0,\alpha}(A_{k+1})}
\right)|x-y|^\alpha.
\end{aligned}
\end{equation*}
Combining this with \eqref{eq:new_holder_same_annulus}, we obtain
\[
[D^\beta u]_{C^{0,\alpha}(E_k)}
\le
[D^\beta u]_{C^{0,\alpha}(A_k)}
+[D^\beta u]_{C^{0,\alpha}(A_{k+1})},
\]
and
\begin{equation}\label{eq:new_Ek_from_star}
\|u\|_{C^{2,\alpha}(E_k)}
\le C\left(
\|u\|_{C^{2,\alpha}(A_k)}
+\|u\|_{C^{2,\alpha}(A_{k+1})}
\right)\le Ce^{-\gamma k}\|u\|_{X_{\gamma,*}}.
\end{equation}

From \eqref{eq:new_localization_forward}, \eqref{eq:new_local_piece_estimate},
and \eqref{eq:new_Ek_from_star}, together with
\eqref{eq:new_chi0_global_estimate}, we have
\begin{equation}\label{eq:new_Xgamma_forward_estimate}
\|u\|_{X_\gamma}
=\|F\|_{C^{2,\alpha}(\R^N)}\le C\left(
\|\chi_0F\|_{C^{2,\alpha}(\R^N)}
+\sup_{k\ge2}\|\chi_kF\|_{C^{2,\alpha}(\R^N)}
\right)\le C\|u\|_{X_{\gamma,*}}.
\end{equation}

{\em Step 5.} Finally, we prove the reverse inequality $
\|u\|_{X_{\gamma,*}}\le C\|u\|_{X_\gamma}.$ 
Since \(w_\gamma^{-1}=e^{-\gamma\langle x\rangle}\), direct differentiation gives $
|D^\sigma(w_\gamma^{-1})(x)|
\le C_\sigma w_\gamma(x)^{-1}$ for any multi-index $|\sigma|\le3$. 
It follows that
\begin{equation}\label{eq:inverse_weight_annular_bounds}
\|w_\gamma^{-1}\|_{C^{2,\alpha}(B_3)}
+
\sup_{k\ge2}e^{\gamma k}
\|w_\gamma^{-1}\|_{C^{2,\alpha}(A_k)}
\le C.
\end{equation}
By \cite[Proposition 1.2.4]{MR3588287} and Leibniz's rule, we have
\[
\|u\|_{C^{2,\alpha}(B_3)}
=\|w_\gamma^{-1}F\|_{C^{2,\alpha}(B_3)}\le C\|w_\gamma^{-1}\|_{C^{2,\alpha}(B_3)}
          \|F\|_{C^{2,\alpha}(B_3)}\le C\|F\|_{C^{2,\alpha}(\R^N)}
=C\|u\|_{X_\gamma}.
\]
For any \(k\ge2\), the same estimate and \eqref{eq:inverse_weight_annular_bounds} yield
\[
e^{\gamma k}\|u\|_{C^{2,\alpha}(A_k)}
=e^{\gamma k}\|w_\gamma^{-1}F\|_{C^{2,\alpha}(A_k)}\le Ce^{\gamma k}
\|w_\gamma^{-1}\|_{C^{2,\alpha}(A_k)}
\|F\|_{C^{2,\alpha}(A_k)}\le C\|F\|_{C^{2,\alpha}(\R^N)}
=C\|u\|_{X_\gamma}.
\]
Therefore,
\[
\|u\|_{X_{\gamma,*}}
=\|u\|_{C^{2,\alpha}(B_3)}
+\sup_{k\ge2}e^{\gamma k}\|u\|_{C^{2,\alpha}(A_k)}\le C\|u\|_{X_\gamma}.
\]
Together with \eqref{eq:new_Xgamma_forward_estimate}, this completes the proof.
\end{proof}

\begin{lemma}
\label{lem:app2_weighted_nemytskii}
Let $G$ be a real analytic function on \(\R\).
Define $$\mathcal N_G(u):=G(u)\quad \text{for}\ u\in X_\gamma.$$
Then the following conclusions hold.

\begin{itemize}
\item[$(i)$] If \(G(0)=0\), then
\(\mathcal N_G:X_\gamma\to X_\gamma\)
is real analytic.

\item[$(ii)$] The Nemytskii map $
\mathcal N_G:X_\gamma\to Z_\gamma$ 
is real analytic.

\item[$(iii)$] There exists \(\varepsilon>0\) such that the map
\(W\mapsto (1+W)^{p-1}\) is real analytic from
\(B_{Z_\gamma}(0,\varepsilon)\) to \(Z_\gamma\). Here $B_{Z_\gamma}(0,\varepsilon)=\{W : ||W||_{Z_{\gamma}}<\varepsilon\}$.
\end{itemize}
\end{lemma}

\begin{proof}
By Lemma \ref{lem:app2_weighted_basic_structure} $(iii)$, there exist \(C_X,C_Z>0\) such that, for any positive integer $m$,
\begin{equation}\label{eq:X_power_estimate}
\|U^m\|_{X_\gamma}
\le
C_X^{m-1}\|U\|_{X_\gamma}^m,
\  \ U\in X_\gamma,
\end{equation}
and
\begin{equation}\label{eq:Z_power_estimate}
\|W^m\|_{Z_\gamma}
\le
C_Z^{m-1}\|W\|_{Z_\gamma}^m,
\  \ W\in Z_\gamma.  
\end{equation}

Choose any $u\in X_{\gamma}$. Thus, there exists a compact interval \(K\subset\R\) such that \(u(\R^N)\subset K\). By \cite[Proposition 1.2.2]{MR3588287}, a direct calculation yields \[
\begin{aligned}\relax
[\partial_{ij}(G(u))]_{C^{0,\alpha}(\R^N)}&
\le
[G''(u)]_{C^{0,\alpha}(\R^N)}|\partial_iu|_\infty|\partial_ju|_\infty
+|G''(u)|_\infty
[\partial_iu]_{C^{0,\alpha}(\R^N)}|\partial_ju|_\infty\\
&+|G''(u)|_\infty|\partial_iu|_\infty
[\partial_ju]_{C^{0,\alpha}(\R^N)}+[G'(u)]_{C^{0,\alpha}(\R^N)}|\partial_{ij}u|_\infty \\
&
+|G'(u)|_\infty[\partial_{ij}u]_{C^{0,\alpha}(\R^N)}\le
C\sum_{j=0}^3\sup_{t\in K}|G^{(j)}(t)|,
\end{aligned}
\]
which implies that
\begin{equation}\label{eq:composition_C2a_bound}
\|G(u)\|_{C^{2,\alpha}}
\le C\sum_{j=0}^3\sup_{t\in K}|G^{(j)}(t)|,
\end{equation}
where \(C\) depends only on \(u\).

By \cite[Theorem 4.1]{MR4332156}, \(G\) admits a holomorphic
extension to an open neighborhood \(\Omega\subset\mathbb C\) of \(K\).
Take \(\rho>0\) such that $
\{z\in\mathbb C:\operatorname{dist}(z,K)\le2\rho\}\subset\Omega.$
Set
\[
A:=1+\max_{0\le j\le3}
\sup_{\operatorname{dist}(z,K)\le\rho}|G^{(j)}(z)|<\infty.
\]
It follows from \cite[Chapter III, Theorem 7.3]{MR1659317} that
\begin{equation}\label{eq:cauchy_derivative_bound}
\sup_{t\in K}\frac{|G^{(m+j)}(t)|}{m!}
\le
A\rho^{-m}, \quad j=0,1,2,3.
\end{equation}
Using \eqref{eq:composition_C2a_bound} and \eqref{eq:cauchy_derivative_bound}, we obtain
\begin{equation}\label{eq:analytic_coefficient_C2alpha_bound}
\left\|\frac{G^{(m)}(u)}{m!}\right\|_{C^{2,\alpha}}
\le
C\sum_{j=0}^3\sup_{t\in K}\frac{|G^{(m+j)}(t)|}{m!}\le
4AC\rho^{-m}.
\end{equation}

If \(G(0)=0\), we define
\[
\widetilde G(t):=
\begin{cases}
\frac{G(t)}{t}, & t\neq0,\\
G'(0), & t=0.
\end{cases}
\]
Hence, \(\widetilde G\) is real analytic on \(\R\). The same argument as in the proof of \eqref{eq:composition_C2a_bound} yields \(\widetilde G(u)\in C^{2,\alpha}(\R^N).\)
Therefore, $$\|G(u)\|_{X_{\gamma}}=\|w_{\gamma}u \widetilde{G}(u)\|_{C^{2,\alpha}}\le C\|u\|_{X_{\gamma}}\|\widetilde{G}(u)\|_{C^{2,\alpha}}.$$ Thus
\(\mathcal N_G:X_\gamma\to X_\gamma\)
is well defined.

Choose \(\psi\in X_\gamma\) satisfying \(\|\psi\|_{X_\gamma}<\rho/(1+C_X)\). It follows from \cite[Chapter III, Theorem 7.3]{MR1659317} that
\[
G(u+\psi)
=
G(u)+\sum_{m=1}^\infty \frac{G^{(m)}(u)}{m!}  \psi^m.
\]
By \eqref{eq:X_power_estimate} and
\eqref{eq:analytic_coefficient_C2alpha_bound}, 
\[
\|\frac{G^{(m)}(u)}{m!}\psi^m\|_{X_\gamma}
\le
C\|\frac{G^{(m)}(u)}{m!}\|_{C^{2,\alpha}}\|\psi^m\|_{X_\gamma} \le4
CA\rho^{-m} C_X^{m-1}\|\psi\|_{X_\gamma}^m.
\]
According to \cite[Definition 2.7]{MR2997362},
\(\mathcal N_G:X_\gamma\to X_\gamma\) is real analytic,
which proves $(i)$.

Let
\(\widehat G(t):=G(t)-G(0).\)
Then \(\widehat G\) is real analytic on \(\R\) and
\(\widehat G(0)=0.\)
By $(i)$, \(u \mapsto  \widehat G(u)\)
is real analytic from \(X_\gamma\) to \(X_\gamma\). Therefore
$G(u)=G(0)+\widehat G(u)\in \R\oplus X_\gamma=Z_\gamma$ for any \(u\in X_\gamma\) and $(ii)$ holds.

Finally, we shall prove $(iii)$. By Lemma \ref{lem:app2_weighted_basic_structure} $(i)$,
there exists \(C_\infty>0\) with $
|W|_\infty\le C_\infty\|W\|_{Z_\gamma}$ for $W\in Z_\gamma.$ 
Let \(0<\varepsilon<\min\{C_\infty^{-1},C_Z^{-1}\}\),
where \(C_Z\) is given in \eqref{eq:Z_power_estimate}. For \(\|W\|_{Z_\gamma}<\varepsilon\), we have
\(|W|_\infty<1\), and thus
\[
(1+W(x))^{p-1}
=
1+\sum_{m=1}^\infty\binom{p-1}{m}W(x)^m,
\quad x\in\R^N.
\]
By Lemma \ref{lem:app2_weighted_basic_structure} $(iii)$,
\[
\sum_{m=1}^\infty
\left\|\binom{p-1}{m}W^m\right\|_{Z_\gamma}
\le
C_Z^{-1}\sum_{m=1}^\infty
\left|\binom{p-1}{m}\right|(C_Z\varepsilon)^m
<\infty.
\]
Therefore, by \cite[Corollary 1.4]{Chaperon2009}, the sum of this power series is real analytic on
\(B_{Z_\gamma}(0,\varepsilon)\).
This proves $(iii)$.
\end{proof}

\section{Proof of Theorem \ref{thm:intro_profiles_v4}}
\label{sec:ql_branch}

Throughout this section, we assume that $N\ge2$ and $2<p<2\cdot 2^*$. Recall that $V_\mu$ is given by \eqref{eq:intro_rescaling}. we prove that the map $\mu\mapsto V_\mu$ is real analytic
from $(0,\infty)$ into $X_\gamma$. By the definitions of \(A\) and \(B\) in \eqref{eq:app2_AB_definition},
\eqref{eq:intro_dual_rescaled} can be rewritten as
\begin{equation}\label{eq:app2_rescaled_dual_eq}
-\Delta V+V\,B(V)=\mu |V|^{p-2}VA(V).
\end{equation}
Fix \(\mu_0>0\), and let $$V_0(y):=V_{\mu_0}(y)=v_{\mu_0^{-1}}\left(y/\sqrt{\mu_0^{-1}}\right),\quad y\in \mathbb{R}^N.$$ 

\begin{lemma}
\label{prop:app2_reference_profile}
There exists \(C>0\) such that, as \(\rho\to\infty\),
\begin{equation}\label{eq:app2_V0_asymptotic}
V_0(\rho)=C\,\rho^{-\frac{N-1}{2}}e^{-\rho}(1+o(1)),
\end{equation}
and
\begin{equation}\label{eq:app2_V0_derivative_bounds}
V_0'(\rho)=O\!\left(\rho^{-\frac{N-1}{2}}e^{-\rho}\right),
\quad
V_0''(\rho)=O\!\left(\rho^{-\frac{N-1}{2}}e^{-\rho}\right).
\end{equation}
\end{lemma}

\begin{proof}
Set \(\lambda_0:=\mu_0^{-1}\).
By \cite[Proposition 4.8]{AdachiShibataWatanabe2018},
there exists \(c_*>0\) such that, as \(\rho\to\infty\),
\begin{equation}\label{eq:app2_u_lambda_estimates}
u_{\lambda_0}(\rho)=c_*\,\rho^{-\frac{N-1}{2}}e^{-\sqrt{\lambda_0}\,\rho}(1+o(1)),
\quad
u_{\lambda_0}'(\rho)=O\!\left(\rho^{-\frac{N-1}{2}}e^{-\sqrt{\lambda_0}\,\rho}\right).
\end{equation}

It follows from \eqref{eq:h_definition} and Taylor's theorem that
\(h(t)=t+O(t^3)\) and \(h'(t)=1+O(t^2)\) as \(t\to0\).
Using \(v_{\lambda_0}=h(u_{\lambda_0})\) and \eqref{eq:app2_u_lambda_estimates}, we obtain
\begin{equation}\label{eq:app2_v_lambda_asymptotic}
v_{\lambda_0}(\rho)
=
c_*\,\rho^{-\frac{N-1}{2}}e^{-\sqrt{\lambda_0}\,\rho}(1+o(1)),
\end{equation}
and
\begin{equation}\label{eq:app2_v_lambda_prime_bound}
v_{\lambda_0}'(\rho)
=h'(u_{\lambda_0}(\rho))\,u_{\lambda_0}'(\rho)
=O\!\left(\rho^{-\frac{N-1}{2}}e^{-\sqrt{\lambda_0}\,\rho}\right).
\end{equation}

Since \(V_0(\rho)=v_{\lambda_0}(\rho/\sqrt{\lambda_0})\),
\eqref{eq:app2_v_lambda_asymptotic} yields \eqref{eq:app2_V0_asymptotic}
with \(C=c_*\lambda_0^{(N-1)/4}>0\) and \eqref{eq:app2_v_lambda_prime_bound} yields 
\begin{equation}\label{eq:app2_V0_prime_bound}
V_0'(\rho)
=\lambda_0^{-1/2}v_{\lambda_0}'(\rho/\sqrt{\lambda_0})
=O\!\left(\rho^{-\frac{N-1}{2}}e^{-\rho}\right).
\end{equation}
Finally, it follows from \eqref{eq:app2_rescaled_dual_eq} that
\begin{equation}\label{eq:app2_V0_second_derivative_equation}
V_0''(\rho)
=
-\frac{N-1}{\rho}V_0'(\rho)
+V_0(\rho)B(V_0(\rho))
-\mu_0V_0(\rho)^{p-1}A(V_0(\rho)).
\end{equation}
By Lemma \ref{lem:app2_AB_analytic} $(ii)$ and \(p>2\), \eqref{eq:app2_V0_asymptotic}, \eqref{eq:app2_V0_prime_bound}, and 
\eqref{eq:app2_V0_second_derivative_equation} yield
\eqref{eq:app2_V0_derivative_bounds}.
\end{proof}

For \(s>N\), define
\[
\mathcal X_s
:=
W^{2,s}_{rad}(\R^N)\cap H^2_{rad}(\R^N),
\  \
\mathcal Y_s
:=
L^s_{rad}(\R^N)\cap L^2_{rad}(\R^N),
\]
equipped with the norms
\[
\|\eta\|_{\mathcal X_s}
:=
\|\eta\|_{W^{2,s}(\R^N)}+\|\eta\|_{H^2(\R^N)},
\  \
\|g\|_{\mathcal Y_s}
:=
|g|_s+|g|_2.
\]
Linearizing \eqref{eq:app2_rescaled_dual_eq} at \(V_0\), we obtain the operator
\(\mathcal L_{\mu_0}:\mathcal X_s\to\mathcal Y_s\) given by
\begin{equation}\label{eq:app3_linearized_operator_definition}
\mathcal L_{\mu_0}\eta
:=
-\Delta \eta
+
\Bigl(
B(V_0)+V_0B'(V_0)
-
\mu_0\bigl((p-1)V_0^{p-2}A(V_0)+V_0^{p-1}A'(V_0)\bigr)
\Bigr)\eta.
\end{equation}

\begin{lemma}
\label{prop:app2_sobolev_isomorphism}
The operator
\(\mathcal L_{\mu_0}:\mathcal X_s\to\mathcal Y_s\)
is an isomorphism.
\end{lemma}

\begin{proof}
Write $
\mathcal L_{\mu_0}=-\Delta+1+K_0,$ 
where
\[
K_0(\rho)
:=
B(V_0)+V_0B'(V_0)
-
\mu_0\bigl((p-1)V_0^{p-2}A(V_0)+V_0^{p-1}A'(V_0)\bigr)-1.
\]
By Lemmas \ref{lem:app2_AB_analytic} and \ref{prop:app2_reference_profile},
\[
K_0(\rho)=O(e^{-\vartheta \rho}),
\  \
\vartheta:=\min\{2,p-2\}>0.
\]
Thus, the operator $\mathcal L_{\mu_0}$ can be seen as a compact perturbation of $-\Delta+1$, which is an isomorphism from $\mathcal X_s$ onto $\mathcal Y_s$. Hence \(\mathcal L_{\mu_0}:\mathcal X_s\to\mathcal Y_s\) is a Fredholm operator of index \(0\).

Let \(\eta\in \mathcal{X}_s \), and set $\xi(x):=\eta(\sqrt{\lambda_0}\,x),$ where
\(\lambda_0=\mu_0^{-1}\). A direct calculation yields $
\mathcal L_{\mu_0}\eta(y)
=
\lambda_0^{-1}\Bigl(\widetilde L_{\lambda_0}\xi\Bigr)\!\left(\frac{y}{\sqrt{\lambda_0}}\right),$ 
where \(\widetilde L_{\lambda_0}\) is the linearized operator of \eqref{eq:intro_dual_semilinear} around
\(v_{\lambda_0}\). By the proof of \cite[Theorem 1.2]{MR5014262}, \(\widetilde L_{\lambda_0}\xi=0\) with
\(\xi\in H^2_{rad}(\R^N)\)
implies that \(\xi=0\). Hence, \(\mathcal L_{\mu_0}\) is injective. Since the Fredholm index of $\mathcal L_{\mu_0}$ is \(0\), it is also surjective. Therefore, \(\mathcal L_{\mu_0}\) is an isomorphism.
\end{proof}

\begin{lemma}
\label{lem:app2_weighted_profile}
 $\nabla V_0/V_0\in C^{0,\alpha}(\R^N; \R^N)$ and $V_0\in X_\gamma$.
\end{lemma}

\begin{proof}
By \eqref{eq:app2_V0_asymptotic}, there exist \(R\ge1\) and positive constants \(C_1,C_2\) such that 
\begin{equation}\label{eq:app2_V0_two_sided}
    C_1\rho^{-\frac{N-1}{2}}e^{-\rho}
    \le V_0(\rho)\le
    C_2\rho^{-\frac{N-1}{2}}e^{-\rho}, \quad \text{for} \ \rho\ge R. 
\end{equation}
Combining this with \eqref{eq:app2_V0_derivative_bounds} yields
\begin{equation}\label{eq:app2_log_derivative_bound}
    \sup_{\rho\ge R}
    \left(
    \left|\frac{V_0'(\rho)}{V_0(\rho)}\right|+
    \left|\frac{V_0''(\rho)}{V_0(\rho)}\right|
    \right)<\infty.
\end{equation}
Note that 
$$\left(\frac{V_0'}{V_0}\right)'(\rho)
=\frac{V_0''(\rho)}{V_0(\rho)}-
\left(\frac{V_0'(\rho)}{V_0(\rho)}\right)^2 .
$$
By \eqref{eq:app2_log_derivative_bound}, 
$\frac{V_0'(\rho)}{V_0(\rho)}, \left(\frac{V_0'}{V_0}\right)'(\rho)\in L^\infty([R,\infty)).$ 

Let
\[
F(x)=\frac{\nabla V_0(x)}{V_0(x)},\quad x\in\mathbb{R}^N.
\]
If \(|x|,|y|\ge R\), then
\[
\begin{aligned}
|F(x)-F(y)|
&=
|
(
\frac{V_0'(|x|)}{V_0(|x|)}
-\frac{V_0'(|y|)}{V_0(|y|)}
)\frac{x}{|x|}
+\frac{V_0'(|y|)}{V_0(|y|)}
(\frac{x}{|x|}-\frac{y}{|y|})
|\\
&\le
|
\int_{|y|}^{|x|}
(\frac{V_0'}{V_0})'(\rho)\,d\rho
|
+|\frac{V_0'(|y|)}{V_0(|y|)}|
|
\frac{x-y}{|x|}
+\frac{|y|-|x|}{|x|\,|y|}\,y
|\\
&\le
\|
(\frac{V_0'}{V_0})'
\|_{L^\infty(R,\infty)}
\bigl||x|-|y|\bigr|+
\|\frac{V_0'}{V_0}\|_{L^\infty(R,\infty)}
(
\frac{|x-y|}{|x|}
+\frac{\bigl||y|-|x|\bigr|}{|x|}
)\\
&\le
[
\|
(\frac{V_0'}{V_0})'
\|_{L^\infty(R,\infty)}
+\frac{2}{|x|}
\|\frac{V_0'}{V_0}\|_{L^\infty(R,\infty)}
]|x-y|\\
&\le
[
\|
(\frac{V_0'}{V_0})'
\|_{L^\infty(R,\infty)}
+\frac{2}{R}
\|\frac{V_0'}{V_0}\|_{L^\infty(R,\infty)}
]|x-y|.
\end{aligned}
\]
If \(x\in B_{R}\) and \(y\in\R^N\setminus B_{R+1}\),
then 
$$|x-y|\ge1\quad \text{and}\quad |F(x)-F(y)|
    \le
    2|F|_\infty|x-y|.$$
Since \(V_0\) is smooth and positive on \(\R^N\), \(\nabla V_0(x)/V_0(x)\) is bounded and Lipschitz on \(\overline{B}_{R+1}\). 
We conclude that $\nabla V_0(x)/V_0(x)$ is bounded and Lipschitz. Thus \(\nabla V_0(x)/V_0(x)\in C^{0,\alpha}(\R^N;\R^N)\).

We next prove \(V_0\in X_\gamma\). Rewrite \eqref{eq:app2_rescaled_dual_eq} as
$-\Delta V_0+V_0=F_0,$ where $
    F_0
    :=
    -V_0\bigl(B(V_0)-1\bigr)
    +
    \mu_0V_0^{p-1}A(V_0).$ 
Set $G_0(t):=-t(B(t)-1)+\mu_0t^{p-1}A(t).$ 
Thus, \(F_0=G_0(V_0)\). 
By Lemma \ref{lem:app2_AB_analytic}, one has
\[G_0(t)=O(t^\sigma)\ \  \text{and}    \  \ G_0'(t)=O(t^{\sigma-1}),\  \ \text{as }t\to0^+,\]
where $\sigma:=\min\{3,p-1\}>1.$

Let $k_0:=\max\{4,\lceil R\rceil+2\},$ and set 
\[
    E_k:=\{x\in\R^N:k-1<|x|<k+2\},\quad k\in\mathbb{N},\ k\ge k_0.
\] 
By \eqref{eq:app2_V0_derivative_bounds} and \eqref{eq:app2_V0_two_sided}, we obtain 
\begin{equation}\label{eq:app2_V0_Ek_bound}
    \|V_0\|_{L^\infty( E_k)}
    +
    \|\nabla V_0\|_{L^\infty( E_k)}
    \le
    Ce^{-k}, \quad k\ge k_0.
\end{equation}
Therefore, 
\[
    \|F_0\|_{L^\infty( E_k)}
    \le
    Ce^{-\sigma k}\quad \text{and}\quad
    \|\nabla F_0\|_{L^\infty( E_k)}
    =
    \|G_0'(V_0)\nabla V_0\|_{L^\infty(E_k)}
    \le
    Ce^{-\sigma k},  \quad k\ge k_0 .
\]
For \(x,y\in E_k\), 
\[
|F_0(x)-F_0(y)|
\le
\|\nabla F_0\|_{L^\infty(E_k)}
\bigl||x|-|y|\bigr|\le
3^{1-\alpha}
\|\nabla F_0\|_{L^\infty(E_k)}
|x-y|^\alpha.
\]
Consequently,
\begin{equation}\label{eq:app2_F0_Ek_holder_bound}
\|F_0\|_{C^{0,\alpha}(E_k)}
\le
\|F_0\|_{L^\infty(E_k)}
+
3^{1-\alpha}\|\nabla F_0\|_{L^\infty(E_k)}\le
Ce^{-\sigma k},
\quad k\ge k_0,
\end{equation}
with \(C\) independent of \(k\).

From \eqref{eq:app2_annuli_definition}, we obtain
\(B_1(x_0)\subset E_k\) for \(k\ge k_0\) and \(x_0\in A_k\). Standard Schauder estimates yield
\[
    \|V_0\|_{C^{2,\alpha}(B_{1/2}(x_0))}
    \le
    C\left(
        \|V_0\|_{C^0(B_1(x_0))}
        +
        \|F_0\|_{C^{0,\alpha}(B_1(x_0))}
    \right),
\]
for a constant \(C\) independent of \(k\) and \(x_0\). Using \eqref{eq:app2_V0_Ek_bound} and \eqref{eq:app2_F0_Ek_holder_bound}, we obtain
\[
    \|V_0\|_{C^{2,\alpha}(B_{1/2}(x_0))}
    \le
    C(e^{-k}+e^{-\sigma k})
    \le
    Ce^{-k}.
\]
Thus,
\begin{equation}\label{eq:app2_V0_C2_decay}
\|V_0\|_{C^2(A_k)}
\le Ce^{-k},
\quad k\ge k_0.
\end{equation}

To estimate the H\"older seminorm of \(D^2V_0\), we compute
for \(x,y\in A_k\), \(x\ne y\), that 
$$\frac{|D^2V_0(x)-D^2V_0(y)|}{|x-y|^\alpha}
\le [D^2V_0]_{C^{0,\alpha}(B_{1/2}(x))}
\le Ce^{-k},
\quad 0<|x-y|\le\frac{1}{4},$$
and 
$$\frac{|D^2V_0(x)-D^2V_0(y)|}{|x-y|^\alpha}
\le 2\cdot4^\alpha
\|D^2V_0\|_{L^\infty(A_k)}
\le Ce^{-k},
\quad |x-y|>\frac{1}{4}.$$
Therefore $
[D^2V_0]_{C^{0,\alpha}(A_k)}
\le Ce^{-k}$ for $k\ge k_0.$
Combining this estimate with \eqref{eq:app2_V0_C2_decay}, we have
\[
\|V_0\|_{C^{2,\alpha}(A_k)}
\le
C\left(
\|V_0\|_{C^2(A_k)}
+[D^2V_0]_{C^{0,\alpha}(A_k)}
\right) \le Ce^{-k},
\quad k\ge k_0.
\]

Noting that \(0<\gamma<1\), we have
\begin{equation}\label{eq:app2_V0_exterior_weighted_bound}
    \sup_{k\ge k_0}
    e^{\gamma k}\|V_0\|_{C^{2,\alpha}(A_k)}
    \le
    C\sup_{k\ge k_0} e^{-(1-\gamma)k}
    <\infty.
\end{equation}
The norm \(\|V_0\|_{C^{2,\alpha}(B_{k_0+1})}\) is finite since
\(V_0\) is smooth on \(\R^N\).
Hence
\begin{equation*}
    \|V_0\|_{C^{2,\alpha}(B_3)}
    +
    \sup_{2\le k<k_0}
    e^{\gamma k}\|V_0\|_{C^{2,\alpha}(A_k)}
    <\infty.
\end{equation*}
Combining this with \eqref{eq:app2_V0_exterior_weighted_bound}, we obtain
\(\|V_0\|_{X_{\gamma,*}}<\infty\).
By Lemma \ref{lem:app2_weighted_norm_equiv}, $V_0\in X_\gamma$. We complete the proof.
\end{proof}

Let \(\zeta\in Y_\gamma\) and set $g:=V_0\zeta.$
By Lemmas \ref{lem:app2_weighted_basic_structure} $(i)$ and \ref{prop:app2_reference_profile}, $
|g(x)|
=
|V_0(x)\zeta(x)|
\le
C e^{-(1+\gamma)|x|}\|\zeta\|_{Y_\gamma}.$
Noting that \(e^{-(1+\gamma)|x|}\in L^s(\R^N)\cap L^2(\R^N)\), we have
\begin{equation}\label{eq:app2_rhs_sobolev_bound}
\|g\|_{\mathcal Y_s}
\le
C\|\zeta\|_{Y_\gamma}.
\end{equation}
By Lemma \ref{prop:app2_sobolev_isomorphism}, there exists \(\eta\in\mathcal X_s\) such that $
\mathcal L_{\mu_0}\eta=g$ in $\R^N.$

Set $W:=\eta/V_0$ and $L_0W:=V_0^{-1}\mathcal L_{\mu_0}(V_0W).$
It follows from \eqref{eq:app2_rescaled_dual_eq} and \eqref{eq:app3_linearized_operator_definition} that 
\begin{equation}\label{eq:app2_L0_quotient_expression}
L_0W
=-\Delta W
-2\frac{\nabla V_0}{V_0}\cdot\nabla W+
\Bigl(
V_0B'(V_0)
-\mu_0\bigl(
(p-2)V_0^{p-2}A(V_0)+V_0^{p-1}A'(V_0)
\bigr)
\Bigr)W.
\end{equation}
In radial coordinates this gives
\begin{equation}\label{eq:app2_L0_radial}
L_0W
=
-W''-
\left(2\frac{V_0'}{V_0}+\frac{N-1}{\rho}\right)W'
+q_0(\rho)W,\quad \rho>0,
\end{equation}
where
\begin{equation}\label{eq:app2_q0_definition}
q_0(\rho)
:=
V_0(\rho)B'(V_0(\rho))
-
\mu_0\Bigl(
(p-2)V_0(\rho)^{p-2}A(V_0(\rho))
+V_0(\rho)^{p-1}A'(V_0(\rho))
\Bigr).
\end{equation}

Let
\begin{equation}\label{eq:app2_m0_definition}
m_0(\rho):=\rho^{N-1}V_0(\rho)^2.
\end{equation}
\eqref{eq:app2_L0_radial} can be written as
\begin{equation}\label{eq:app2_L0_divergence_form}
L_0W
=
-\frac{1}{m_0(\rho)}
\bigl(m_0(\rho)W'(\rho)\bigr)'
+q_0(\rho)W(\rho).
\end{equation}
It then follows from \eqref{eq:app2_V0_asymptotic} that
\begin{equation}\label{eq:app2_m0_asymptotic}
m_0(\rho)=C^2e^{-2\rho}(1+o(1)),
\quad \text{as}\  \rho\to\infty.
\end{equation}

\begin{lemma}
\label{lem:app2_weighted_coeffs}
Let \(\vartheta:=\min\{2,p-2\}\).
Then
\begin{equation}\label{eq:app2_q0_decay}
q_0(\rho)=O(e^{-\vartheta\rho})
\quad\text{as }\rho\to\infty,
\end{equation}
and \(q_0(|\cdot|)\in Y_\gamma\).
Moreover, $
V_0^{p-2}$ and $V_0^{p-2}A(V_0)$ belong to $Y_\gamma.$
\end{lemma}

\begin{proof}
By \eqref{eq:app2_q0_definition}, we have $q_0(|x|)=H(V_0(x)),$ where
\[
H(t):=tB'(t)-\mu_0\bigl((p-2)t^{p-2}A(t)+t^{p-1}A'(t)\bigr),
\quad t>0.
\]
Differentiating \(H\), we obtain
\[
tH'(t)
=tB'(t)+t^2B''(t)-\mu_0\bigl((p-2)^2t^{p-2}A(t)+(2p-3)t^{p-1}A'(t)+t^pA''(t)\bigr).
\]
By Lemma \ref{lem:app2_AB_analytic}, we obtain, as \(t\to0^+\),
\begin{equation*}
    H(t)=O(t^2)+O(t^{p-2})+O(t^p)=O(t^\vartheta),
\end{equation*}
\begin{equation*}
    tH'(t)=O(t^2)+O(t^{p-2})+O(t^p)=O(t^\vartheta).
\end{equation*}
It follows from \eqref{eq:app2_V0_asymptotic} that there exists \(R\ge1\) such that
\[
V_0(\rho)\le Ce^{-\rho} \quad \text{and}\quad
|H(V_0(\rho))|+|V_0(\rho)H'(V_0(\rho))|
\le CV_0(\rho)^\vartheta, \quad \text{for }\rho\ge R,
\]
which yields \eqref{eq:app2_q0_decay}.
Moreover, Lemma \ref{lem:app2_weighted_profile} and the identity
\[
\nabla q_0 
=H'(V_0)\nabla V_0
=\bigl(V_0H'(V_0)\bigr)\frac{\nabla V_0}{V_0}
\]
give
\begin{equation}\label{eq:app2_q0_pointwise_decay}
|q_0(x)|+|\nabla q_0(x)|\le Ce^{-\vartheta|x|},
\quad |x|\ge R.
\end{equation}

Let \(k_0:=\max\{4,\lceil R\rceil+2\}\) and set
\[
E_k:=\{x\in\R^N:k-1<|x|<k+2\},\quad k\in \mathbb{N},\  k\ge k_0.
\]
Then
\[
\|q_0\|_{L^\infty(E_k)}
+\|\nabla q_0\|_{L^\infty(E_k)}
\le Ce^{-\vartheta k},
\quad k\ge k_0.
\]
Arguing as in the proof of \eqref{eq:app2_F0_Ek_holder_bound}, we obtain
\begin{equation}\label{eq:app2_q0_annular_holder}
\|q_0\|_{C^{0,\alpha}(E_k)}\le Ce^{-\vartheta k},
\quad k\ge k_0,
\end{equation}
where \(C\) is independent of \(k\).
Since \(H\in C^\infty((0,\infty))\) and \(V_0\) is smooth,
positive and radial, \(q_0=H(V_0)\) is smooth and radial on \(\R^N\). The pointwise estimate \eqref{eq:app2_q0_pointwise_decay}, together with smoothness on compact sets,
shows that \(q_0\) is bounded and globally Lipschitz, and hence
\(q_0\in C^{0,\alpha}_{rad}(\R^N)\).
Finally, since \(A_k\subset E_k\) and \(\gamma<\vartheta\),
it follows from \eqref{eq:app2_q0_annular_holder} that
\[
\|q_0\|_{Y_{\gamma,*}}
=
\|q_0\|_{C^{0,\alpha}(B_3)}
+
\sup_{k\ge2}e^{\gamma k}
\|q_0\|_{C^{0,\alpha}(A_k)}
<\infty.
\]
The assertion \(q_0\in Y_\gamma\) follows from
Lemma \ref{lem:app2_weighted_norm_equiv}.

Note that
\begin{equation*}
\nabla(V_0^{p-2})
=(p-2)V_0^{p-2}\frac{\nabla V_0}{V_0}, 
\end{equation*}
and
\begin{equation*}
\nabla\bigl(V_0^{p-2}A(V_0)\bigr)
=V_0^{p-2}\bigl((p-2)A(V_0)+V_0A'(V_0)\bigr)
\frac{\nabla V_0}{V_0}.
\end{equation*}
It follows from Lemmas \ref{lem:app2_AB_analytic}, \ref{lem:app2_weighted_profile} and \eqref{eq:app2_V0_asymptotic} that, for \(k\ge k_0\),
\begin{equation*}
   \|V_0^{p-2}\|_{L^\infty(E_k)}
+\|\nabla(V_0^{p-2})\|_{L^\infty(E_k)}
\le Ce^{-(p-2)k}, 
\end{equation*}
\begin{equation*}
    \|V_0^{p-2}A(V_0)\|_{L^\infty(E_k)}
+\|\nabla(V_0^{p-2}A(V_0))\|_{L^\infty(E_k)}
\le Ce^{-(p-2)k}.
\end{equation*}
Since \(\gamma<p-2\), arguing as above for $q_0$ gives
\(V_0^{p-2},V_0^{p-2}A(V_0)\in Y_\gamma\).
\end{proof}

\begin{proposition}
\label{prop:app2_exterior_quotient_estimate}

Let \(\eta\in\mathcal X_s\) be the unique solution of 
\[
\mathcal L_{\mu_0}\eta=V_0\zeta\quad\text{in }\mathbb R^N,\quad \zeta\in Y_\gamma.
\] Then \(W:=\eta/V_0\in Z_\gamma\) and
\begin{equation}\label{eq:app2_global_quotient_Z_bound}
\|W\|_{Z_\gamma}\le C\|\zeta\|_{Y_\gamma}
\end{equation}
for some \(C>0\). Here, the constant \(C\) depends only on \(N,p,\alpha,\gamma,s,\mu_0\).
\end{proposition}

\begin{proof}
{\em Step 1.}
Owing to Lemma \ref{prop:app2_sobolev_isomorphism} and \eqref{eq:app2_rhs_sobolev_bound}, there holds $
\|\eta\|_{\mathcal X_s}\le C\|\zeta\|_{Y_\gamma}.$
 Then the Sobolev embedding implies
\begin{equation}\label{eq:app2_eta_bounded_gradient}
\|\eta\|_{W^{1,\infty}(\mathbb R^N)}\le C\|\zeta\|_{Y_\gamma}.
\end{equation} This implies that
\(\eta\in W^{1,\infty}(\mathbb R^N)\hookrightarrow
C^{0,\alpha}(\mathbb R^N)\).

By Lemmas \ref{lem:app2_weighted_basic_structure} $(ii)$--$(iii)$ and \ref{lem:app2_weighted_profile}, we have
\(V_0\zeta\in Y_\gamma\hookrightarrow C^{0,\alpha}(\mathbb R^N)\).
 Let \(P_0\) be the function defined in \(\mathbb R^N\) by
\[
P_0=B(V_0)+V_0B'(V_0)
-\mu_0\bigl((p-1)V_0^{p-2}A(V_0)+V_0^{p-1}A'(V_0)\bigr).
\] 
Since \(A\) and \(B\) are real analytic by Lemma \ref{lem:app2_AB_analytic}, 
Lemma \ref{lem:app2_weighted_profile} and \(V_0>0\) imply that
\(P_0\in C^{0,\alpha}_{\mathrm{loc}}(\mathbb R^N)\).
Set \(F:=V_0\zeta-P_0\eta\).
Hence, \(F\in C^{0,\alpha}_{\mathrm{loc}}(\mathbb R^N)\).
In view of \eqref{eq:app3_linearized_operator_definition},
$-\Delta\eta=F$ in $\mathcal D'(\mathbb R^N).$
Interior Schauder regularity therefore yields
\(\eta\in C_{\mathrm{loc}}^{2,\alpha}(\mathbb R^N)\).
Since \(V_0\) is smooth and \(V_0>0\), we have \(W\in C^{2,\alpha}_{\mathrm{loc}}(\mathbb R^N)\).

{\em Step 2.}
By \(W=\eta/V_0\) and by the definition of \(m_0\) in \eqref{eq:app2_m0_definition}, we have that 
\[
m_0(\rho)W'(\rho)=\rho^{N-1}
\bigl(V_0(\rho)\eta'(\rho)-V_0'(\rho)\eta(\rho)\bigr).
\] 
Putting \eqref{eq:app2_eta_bounded_gradient} and Lemma \ref{prop:app2_reference_profile} together we obtain
\begin{equation}\label{eq:app2_m0Wp_limit_zero_corrected}
|m_0(\rho)W'(\rho)|\le C\rho^{(N-1)/2}e^{-\rho}\|\zeta\|_{Y_\gamma}
\rightarrow0\quad \text{as } \rho\to\infty
\end{equation}
and there exist $0<\varepsilon<\vartheta$ and $R_1>0$ such that
\begin{equation}\label{eq:app2_W_crude_growth}
|W(\rho)|\le C\|\zeta\|_{Y_\gamma}\rho^{(N-1)/2}e^\rho
\le C_\varepsilon\|\zeta\|_{Y_\gamma}e^{(1+\varepsilon)\rho},\quad \text{for}\ \rho\ge R_1.
\end{equation} 
Here $
\vartheta:=\min\{2,p-2\}.$

By \eqref{eq:app2_m0_asymptotic}, \eqref{eq:app2_q0_decay} and \eqref{eq:app2_W_crude_growth}, we obtain
\[
\int_R^\infty m_0(t)|\zeta(t)-q_0(t)W(t)|\,\dd t
\le C_\varepsilon\|\zeta\|_{Y_\gamma}
\int_R^\infty\bigl(e^{-(2+\gamma)t}+e^{-(1+\vartheta-\varepsilon)t}\bigr)\,\dd t
<\infty,\quad \text{for}\ R\ge R_1.
\]
Since \(L_0W=\zeta\), it follows from \eqref{eq:app2_L0_divergence_form} that $
\bigl(m_0(\rho)W'(\rho)\bigr)'
=-m_0(\rho)\bigl(\zeta(\rho)-q_0(\rho)W(\rho)\bigr).$
Integrating this identity over \([\rho,T]\), where \(T>\rho\ge R_1\), gives
\[
m_0(\rho)W'(\rho)-m_0(T)W'(T)
=\int_\rho^T m_0(t)\bigl(\zeta(t)-q_0(t)W(t)\bigr)\,\dd t.
\] Owing to \eqref{eq:app2_m0Wp_limit_zero_corrected} and \(m_0(\zeta-q_0W)\in L^1([R_1,\infty))\), there holds
\begin{equation}\label{eq:app2_Wprime_integral_representation}
m_0(\rho)W'(\rho)=\int_\rho^\infty m_0(t)\bigl(\zeta(t)-q_0(t)W(t)\bigr)\,\dd t.
\end{equation}

Let \(K(\rho,\cdot)\) be the function defined in \([R,\infty)\) by
\[
K(\rho,t):=\int_R^{\min\{\rho,t\}}\frac{m_0(t)}{m_0(s)}\,\dd s,
\quad \rho\ge R\ge R_1.
\] 
By \eqref{eq:app2_m0_asymptotic}, after increasing \(R_1\) if necessary, we have
\begin{equation}\label{eq:app2_m0_ratio_uniform_corrected}
\frac{m_0(t)}{m_0(s)}\le Ce^{-2(t-s)},\quad t\ge s\ge R_1.
\end{equation} Combining this with the definition of \(K\), we have
\begin{equation}\label{eq:app2_kernel_bound}
0\le K(\rho,t)\le Ce^{-2(t-\rho)_+},\quad\rho,t\ge R.
\end{equation}
By \eqref{eq:app2_Wprime_integral_representation} and Fubini's theorem, we obtain
\begin{equation}\label{eq:app2_W_integral_representation}
\begin{aligned}
W(\rho)-W(R)
&=\int_R^\rho\int_s^\infty
\frac{m_0(t)}{m_0(s)}\bigl(\zeta(t)-q_0(t)W(t)\bigr)\,\dd t\,\dd s\\
&=\int_R^\infty K(\rho,t)\bigl(\zeta(t)-q_0(t)W(t)\bigr)\,\dd t.
\end{aligned}
\end{equation} 

In the following bootstrap argument, \(C\) denotes a generic positive
constant depending only on \(R,\beta,\zeta\) 
whose value may vary from line to line.
It follows from \eqref{eq:app2_W_crude_growth} that
$|W(\rho)|\le Ce^{(1+\varepsilon)\rho}$, for $\rho\ge R\ge R_1.$
Suppose that \(W\) satisfies
$|W(\rho)|\le Ce^{\beta\rho}$ for \(\rho\ge R\)
and some \(0\le\beta<2+\vartheta\).
Lemma \ref{lem:app2_weighted_basic_structure} $(i)$ and
\eqref{eq:app2_q0_decay} yield
\[
|\zeta(t)-q_0(t)W(t)|
\le e^{-\gamma t}\|\zeta\|_{Y_\gamma}
   +Ce^{(\beta-\vartheta)t},
\quad t\ge R.
\]
Since \(e^{-\gamma t}\in L^1([R,\infty))\), combining this estimate with
\eqref{eq:app2_kernel_bound} and
\eqref{eq:app2_W_integral_representation} gives
\[
\begin{aligned}
|W(\rho)|
&\le C
   +C\int_R^\infty
     e^{-2(t-\rho)_+}e^{(\beta-\vartheta)t}\,\dd t\\
&\le C
\begin{cases}
1,&0\le\beta<\vartheta,\\
1+\rho,&\beta=\vartheta,\\
e^{(\beta-\vartheta)\rho},&\vartheta<\beta<2+\vartheta.
\end{cases}
\end{aligned}
\]
If \(0\le\beta<\vartheta\), the estimate above yields
\(W\in L^\infty([R,\infty))\).
If \(\beta>\vartheta\), the estimate above  improves the exponent from
\(\beta\) to \(\beta-\vartheta\).
In the remaining case \(\beta=\vartheta\), the bound
\(1+\rho\le Ce^{\vartheta\rho/2}\) gives $
|W(\rho)|\le Ce^{\vartheta\rho/2}.$
Since \(\vartheta/2<\vartheta\), applying the  estimate above once more
yields \(W\in L^\infty([R,\infty))\).
We can continue this argument, starting with
\(\beta=1+\varepsilon\), and deduce in finitely many steps that
\(W\in L^\infty([R,\infty))\) for any \(R\ge R_1\).

It follows from \eqref{eq:app2_W_integral_representation} and \(\|W\|_{L^\infty([R,\infty))}<\infty\) that
\[
\sup_{\rho\ge R}|W(\rho)|
\le |W(R)|+C\|\zeta\|_{Y_\gamma}
+Ce^{-\vartheta R}\sup_{\rho\ge R}|W(\rho)|.
\] Here the constant \(C\) is independent of \(R\) and \(\zeta\). Taking \(R_0\ge\max\{R_1,2\}\) sufficiently large, we ensure that \(Ce^{-\vartheta R_0}\le\tfrac12\), which implies that
\begin{equation}\label{eq:app2_exterior_sup_W_bound}
\sup_{\rho\ge R_0}|W(\rho)|
\le C\bigl(|W(R_0)|+\|\zeta\|_{Y_\gamma}\bigr).
\end{equation} 
Equations \eqref{eq:app2_q0_decay}, \eqref{eq:app2_Wprime_integral_representation},
and \eqref{eq:app2_m0_ratio_uniform_corrected},  together with
Lemma \ref{lem:app2_weighted_basic_structure} $(i)$, yield
\begin{equation}\label{eq:app2_exterior_Wprime_bound_corrected}
\begin{aligned}
|W'(\rho)|
&\le C\int_\rho^\infty e^{-2(t-\rho)}
\left(e^{-\gamma t}\|\zeta\|_{Y_\gamma}
+e^{-\vartheta t}\sup_{\tau\ge R_0}|W(\tau)|\right)\,\dd t\\
&\le Ce^{-\gamma\rho}\|\zeta\|_{Y_\gamma}
+Ce^{-\vartheta\rho}\sup_{\tau\ge R_0}|W(\tau)|\\
&\le Ce^{-\gamma\rho}
\bigl(|W(R_0)|+\|\zeta\|_{Y_\gamma}\bigr),\quad\text{for}\ \rho\ge R_0,
\end{aligned}
\end{equation}
where the last inequality follows from
\eqref{eq:app2_exterior_sup_W_bound} and \(\gamma<\vartheta\).
Thus, \(W'\in L^1([R_0,\infty))\) and hence
\[c:=\lim_{\rho\to\infty}W(\rho)\in\mathbb R.\]

Let \(\phi\) be the function defined in \(\mathbb R^N\) by
$\phi(x):=W(x)-c$ for $x\in\mathbb R^N.$ Putting \eqref{eq:app2_exterior_sup_W_bound} and \eqref{eq:app2_exterior_Wprime_bound_corrected} together we obtain
\begin{equation}\label{eq:app2_exterior_phi_bound_corrected}
\phi(\rho)=-\int_\rho^\infty W'(t)\,\dd t,\quad
|\phi(\rho)|\le Ce^{-\gamma\rho}\bigl(|W(R_0)|+\|\zeta\|_{Y_\gamma}\bigr)
\end{equation}
and
\begin{equation}\label{eq:app2_exterior_W_bound}
|c|+\sup_{\rho\ge R_0}|W(\rho)|\le 2\sup_{\rho\ge R_0}|W(\rho)|
\le C\bigl(|W(R_0)|+\|\zeta\|_{Y_\gamma}\bigr).
\end{equation}

{\em Step 3.}
Set
\[
K_{R_0}:=\lceil R_0\rceil+1,\quad I_k:=[k-1,k+2],\quad \text{for}\ k\in\mathbb N,\ k\ge K_{R_0}.
 \] Let \(e_1\) be any unit vector in \(\mathbb R^N\).
Since \(|I_k|=3\), we have $
\|w_\gamma^{-1}(\cdot e_1)\|_{C^{0,\alpha}(I_k)}
\le Ce^{-\gamma k}$
and
\begin{equation}\label{eq:app2_h_interval_holder_bound}
\|\zeta(\cdot e_1)\|_{C^{0,\alpha}(I_k)}
=\|w_\gamma^{-1}(\cdot e_1)(w_\gamma \zeta)(\cdot e_1)\|_{C^{0,\alpha}(I_k)}\le Ce^{-\gamma k}\|\zeta\|_{Y_\gamma}.
\end{equation} 
Since \(q_0(|\cdot|)\in Y_\gamma\) by
Lemma \ref{lem:app2_weighted_coeffs}, the estimate above for
\(w_\gamma^{-1}\) and the H\"older product inequality yield
\begin{equation}\label{eq:app2_q0_interval_holder_bound}
\|q_0\|_{C^{0,\alpha}(I_k)}
\le C
\|w_\gamma^{-1}(\cdot e_1)\|_{C^{0,\alpha}(I_k)}
\|w_\gamma q_0(|\cdot|)\|_{C^{0,\alpha}(\mathbb R^N)}\le Ce^{-\gamma k}\|q_0(|\cdot|)\|_{Y_\gamma},
\quad k\ge K_{R_0},
\end{equation}
where \(C>0\) is independent of \(k\).

Let \(b_0\) be the function defined in \([R_0,\infty)\) by
\[b_0(\rho):=2\frac{V_0'(\rho)}{V_0(\rho)}+\frac{N-1}{\rho}.\] 
By \eqref{eq:app2_log_derivative_bound} and \eqref{eq:app2_q0_interval_holder_bound}, one has 
\[
b_0'=2\left(\frac{V_0''}{V_0}-\frac{(V_0')^2}{V_0^2}\right)-\frac{N-1}{\rho^2},
\quad \|b_0\|_{L^\infty(R_0,\infty)}+\|b_0'\|_{L^\infty(R_0,\infty)}<\infty,\]
and
\[
\sup_{k\ge K_{R_0}}\bigl(\|b_0\|_{C^{0,\alpha}(I_k)}+\|q_0\|_{C^{0,\alpha}(I_k)}\bigr)<\infty.
\]

Since \(L_0W=\zeta\) and \(W=\phi+c\),
\eqref{eq:app2_L0_radial} yields
\[
-\phi''-b_0\phi'+q_0\phi
=\zeta-cq_0,\quad\text{on}\ [R_0,\infty).
\]
Putting \eqref{eq:app2_exterior_phi_bound_corrected},
\eqref{eq:app2_exterior_W_bound}, \eqref{eq:app2_h_interval_holder_bound} and
\eqref{eq:app2_q0_interval_holder_bound} together we obtain
\begin{equation*}
 \|\phi\|_{C^0(I_k)}
+\|\zeta-cq_0\|_{C^{0,\alpha}(I_k)}
\le Ce^{-\gamma k}\bigl(|W(R_0)|+\|\zeta\|_{Y_\gamma}\bigr).
\end{equation*} 
Combining this with the interior Schauder estimate \cite[Theorem 6.2]{MR1814364}, we obtain
\begin{equation}\label{eq:app2_rhs_interval_holder_bound}
\|\phi\|_{C^{2,\alpha}([k,k+1])}
\le C\bigl(\|\phi\|_{C^0(I_k)}+\|\zeta-cq_0\|_{C^{0,\alpha}(I_k)}\bigr)\le Ce^{-\gamma k}\bigl(|W(R_0)|+\|\zeta\|_{Y_\gamma}\bigr).
\end{equation}
Here $C$ is independent of $k$. 
Putting \eqref{eq:app2_exterior_Wprime_bound_corrected}, \eqref{eq:app2_exterior_W_bound} and \eqref{eq:app2_rhs_interval_holder_bound}  together we obtain
\begin{equation}\label{eq:app2_exterior_combined_bound}
|c|+\sup_{\rho\ge R_0}|W(\rho)|
+\sup_{\rho\ge R_0}e^{\gamma\rho}|W'(\rho)|+\sup_{k\ge K_{R_0}}e^{\gamma k}\|\phi\|_{C^{2,\alpha}([k,k+1])}
\le C\bigl(|W(R_0)|+\|\zeta\|_{Y_\gamma}\bigr).
\end{equation}

{\em Step 4.}
Set $R_*:=K_{R_0}+2.$
Since \(V_0\) is positive, we have
\begin{equation}\label{eq:app2_interior_W_C0_bound}
\|W\|_{C^0(B_{R_*})}+|W(R_0)|
\le2\left(\min_{\overline{B}_{R_*}}V_0\right)^{-1}
|\eta|_\infty
\le C_{R_0}\|\zeta\|_{Y_\gamma}.
\end{equation} Combining this with \eqref{eq:app2_exterior_combined_bound} yields 
\begin{equation}\label{eq:app2_exterior_to_global_bound}
|c|+\sup_{k\ge K_{R_0}}e^{\gamma k}\|\phi\|_{C^{2,\alpha}([k,k+1])}
\le C\|\zeta\|_{Y_\gamma}.
\end{equation} By the interior Schauder estimate \cite[Theorem 6.2]{MR1814364}, Lemma \ref{lem:app2_weighted_basic_structure} $(ii)$ and \eqref{eq:app2_interior_W_C0_bound} yield
\[
\|W\|_{C^{2,\alpha}(B_{K_{R_0}+1})}
\le C\bigl(\|\zeta\|_{C^{0,\alpha}(B_{R_*})}+\|W\|_{C^0(B_{R_*})}\bigr)\le C\|\zeta\|_{Y_\gamma}.
\] 
This, together with \eqref{eq:app2_exterior_to_global_bound}, gives 
\begin{equation}\label{eq:app2_step5_compact_phi_bound}
\|\phi\|_{C^{2,\alpha}(B_{K_{R_0}+1})}
\le\|W\|_{C^{2,\alpha}(B_{K_{R_0}+1})}+|c|
\le C\|\zeta\|_{Y_\gamma}.
\end{equation}

{\em Step 5.}
By Step 1, we have \(W\in C^{2,\alpha}_{\mathrm{loc}}(\mathbb R^N)\). Thus \(\phi\in C^{2,\alpha}_{\mathrm{loc}}(\mathbb R^N)\).
Fix \(k\in\mathbb N\) with \(k\ge2\), and set \(\rho:=|x|\) for \(x\in\overline A_k\).
Since \(\phi\) is radial, a direct calculation yields, for \(1\le i,j\le N\),
\[
\partial_i\phi(x)
=\phi'(\rho)\frac{x_i}{\rho},\quad
\partial_{ij}\phi(x)=\phi''(\rho)\frac{x_i x_j}{\rho^2}
+\frac{\phi'(\rho)}{\rho}
\left(\delta_{ij}-\frac{x_i x_j}{\rho^2}\right).
\]
For \(x,y\in\overline A_k\), a direct computation yields
\begin{equation}\label{eq:app2_radial_coefficient_difference_bounds}
\begin{aligned}
\left|\frac{x_i}{|x|}-\frac{y_i}{|y|}\right|
&\le \min\left\{2,\frac{2}{k}|x-y|\right\},\\
\left|\frac{x_i x_j}{|x|^2}-\frac{y_i y_j}{|y|^2}\right|
&\le \min\left\{2,\frac{4}{k}|x-y|\right\},\\
\left|\frac1{|x|}\left(\delta_{ij}-\frac{x_i x_j}{|x|^2}\right)
-\frac1{|y|}\left(\delta_{ij}-\frac{y_i y_j}{|y|^2}\right)\right|
&\le \min\left\{\frac{2}{k},\frac{6}{k^2}|x-y|\right\},
\quad 1\le i,j\le N.
\end{aligned}
\end{equation}
Since \(\min\{1,s\}\le s^\alpha\) for \(s\ge0\), these estimates imply
\begin{equation}\label{eq:app2_radial_coefficient_holder_bounds}
\begin{aligned}
\max_{1\le i\le N}
\left\|\frac{x_i}{\rho}\right\|_{C^{0,\alpha}(\overline A_k)}
&\le 1+2k^{-\alpha},\\
\max_{1\le i,j\le N}
\left\|\frac{x_i x_j}{\rho^2}\right\|_{C^{0,\alpha}(\overline A_k)}
&\le 1+4k^{-\alpha},\\
\max_{1\le i,j\le N}
\left\|\frac1\rho\left(\delta_{ij}-\frac{x_i x_j}{\rho^2}\right)\right\|_{C^{0,\alpha}(\overline A_k)}
&\le k^{-1}+6k^{-1-\alpha}.
\end{aligned}
\end{equation}
Since \(x\mapsto |x|\) is \(1\)-Lipschitz and
\(\bigl||x|-|y|\bigr|\le1\) for \(x,y\in\overline A_k\), we have
\begin{equation}\label{eq:app2_radial_derivative_holder_bounds}
|\phi'(|x|)-\phi'(|y|)|
\le \|\phi''\|_{L^\infty([k,k+1])}|x-y|^\alpha,\quad
|\phi''(|x|)-\phi''(|y|)|
\le [\phi'']_{C^{0,\alpha}([k,k+1])}|x-y|^\alpha.
\end{equation}

Putting \eqref{eq:app2_radial_coefficient_difference_bounds}, \eqref{eq:app2_radial_coefficient_holder_bounds}, and \eqref{eq:app2_radial_derivative_holder_bounds} together, we obtain, for \(1\le i,j\le N\),
\[
\|\partial_i\phi\|_{L^\infty(\overline A_k)}
\le \|\phi'\|_{L^\infty([k,k+1])},\]
\[\|\partial_{ij}\phi\|_{L^\infty(\overline A_k)}
\le \|\phi''\|_{L^\infty([k,k+1])}
+\|\phi'\|_{L^\infty([k,k+1])},\] 
\[
\begin{aligned}
[\partial_{ij}\phi]_{C^{0,\alpha}(\overline A_k)}
&\le
\left\|\frac{x_i x_j}{\rho^2}\right\|_{L^\infty(\overline A_k)}
[\phi''(|\cdot|)]_{C^{0,\alpha}(\overline A_k)}
+\left[\frac{x_i x_j}{\rho^2}\right]_{C^{0,\alpha}(\overline A_k)}
\|\phi''\|_{L^\infty([k,k+1])}\\
&\quad+
\left\|\frac1\rho\left(\delta_{ij}-\frac{x_i x_j}{\rho^2}\right)\right\|_{L^\infty(\overline A_k)}
[\phi'(|\cdot|)]_{C^{0,\alpha}(\overline A_k)}\\
&\quad+
\left[\frac1\rho\left(\delta_{ij}-\frac{x_i x_j}{\rho^2}\right)\right]_{C^{0,\alpha}(\overline A_k)}
\|\phi'\|_{L^\infty([k,k+1])}\\
&\le C\left(
\|\phi'\|_{L^\infty([k,k+1])}
+\|\phi''\|_{L^\infty([k,k+1])}
+[\phi'']_{C^{0,\alpha}([k,k+1])}
\right),
\end{aligned}
\]
which implies that $
\|\phi\|_{C^{2,\alpha}(\overline A_k)}
\le C\|\phi\|_{C^{2,\alpha}([k,k+1])}$ for $k\ge2,$
where \(C>0\) depends only on \(N\) and \(\alpha\).
Combining this with \eqref{eq:app2_exterior_to_global_bound}, we obtain
\begin{equation}\label{eq:app2_step5_annular_exterior_bound}
\sup_{k\ge K_{R_0}}e^{\gamma k}\|\phi\|_{C^{2,\alpha}(A_k)}
\le C\|\zeta\|_{Y_\gamma}.
\end{equation}

Since \(\overline A_k\subset B_{K_{R_0}+1}\) for \(2\le k<K_{R_0}\), \eqref{eq:app2_step5_compact_phi_bound} gives
\begin{equation*}
\sup_{2\le k<K_{R_0}}e^{\gamma k}\|\phi\|_{C^{2,\alpha}(A_k)}
\le C\|\zeta\|_{Y_\gamma}.
\end{equation*}
Combining this with
\eqref{eq:app2_step5_annular_exterior_bound}, we obtain
\begin{equation*}
\|\phi\|_{C^{2,\alpha}(B_3)}
+\sup_{k\ge2}e^{\gamma k}\|\phi\|_{C^{2,\alpha}(A_k)}
\le C\|\zeta\|_{Y_\gamma}.
\end{equation*} Thus Lemma \ref{lem:app2_weighted_norm_equiv} yields \(\phi\in X_\gamma\) and $
\|\phi\|_{X_\gamma}\le C\|\zeta\|_{Y_\gamma}.$ 
Combining this with \eqref{eq:app2_exterior_to_global_bound} yields $
\|W\|_{Z_\gamma}
=|c|+\|\phi\|_{X_\gamma}
\le C\|\zeta\|_{Y_\gamma}.$
\end{proof}

% Replace only the proposition with label prop:app2_exterior_quotient_estimate and its proof.
% Existing manuscript macros, bibliography keys, and preceding results are used.

We now define \(L_0W\) for any \(W\in Z_\gamma\) by \eqref{eq:app2_L0_quotient_expression}.
The following proposition shows that $L_0$ is an isomorphism from \(Z_\gamma\) onto \(Y_\gamma\).

\begin{proposition}
\label{prop:weighted_inverse_rescaled}
The operator
\(L_0:Z_\gamma\to Y_\gamma\)
is an isomorphism. 
\end{proposition}

\begin{proof}
Let $W=c+\phi\in Z_\gamma=\R\oplus X_\gamma,$ and set $G:=w_\gamma\phi.$
Using \(w_\gamma=e^{\gamma\langle x\rangle}\), we deduce that 
\[
    \frac{\nabla w_\gamma}{w_\gamma}=\gamma\nabla\langle x\rangle,
    \quad
    w_\gamma\Delta(w_\gamma^{-1})
    =
    -\gamma\Delta\langle x\rangle
    +\gamma^2|\nabla\langle x\rangle|^2.
\]
By differentiating \(\phi=w_\gamma^{-1}G\), we obtain
\begin{equation*}
    w_\gamma\Delta\phi
=
\Delta G
-2\frac{\nabla w_\gamma}{w_\gamma}\cdot\nabla G
+
\bigl(w_\gamma\Delta(w_\gamma^{-1})\bigr)G,
\end{equation*}
\begin{equation*}
    w_\gamma\left(\frac{\nabla V_0}{V_0}\cdot\nabla\phi\right)
=
\frac{\nabla V_0}{V_0}\cdot\nabla G
-
\left(
\frac{\nabla V_0}{V_0}\cdot
\frac{\nabla w_\gamma}{w_\gamma}
\right)G.
\end{equation*}
Combining this with \cite[Proposition 1.2.2]{MR3588287} and Lemma \ref{lem:app2_weighted_profile} yields
\[
\|w_\gamma\Delta\phi\|_{C^{0,\alpha}}
+
\left\|
w_\gamma
\frac{\nabla V_0}{V_0}\cdot\nabla\phi
\right\|_{C^{0,\alpha}}
\le
C\|G\|_{C^{2,\alpha}}
=C\|\phi\|_{X_\gamma},
\]
which implies that
\begin{equation}\label{eq:app2_quotient_diff_part_bound}
\left\|
-\Delta W
-2\frac{\nabla V_0}{V_0}\cdot\nabla W
\right\|_{Y_\gamma}
\le C\|\phi\|_{X_\gamma}
\le C\|W\|_{Z_\gamma}.
\end{equation}
Moreover, by Lemmas \ref{lem:app2_weighted_basic_structure} $(iii)$ and \ref{lem:app2_weighted_coeffs}, we obtain 
$\|q_0 W\|_{Y_{\gamma}}\le C\|W\|_{Z_{\gamma}}\|q_0\|_{Y_{\gamma}}.$ We conclude that $L_0$ is a bounded linear operator.

By Lemma \ref{prop:app2_sobolev_isomorphism}
and Proposition \ref{prop:app2_exterior_quotient_estimate},
\(L_0:Z_\gamma\to Y_\gamma\) is surjective.
Assume that \(W\) satisfies \(L_0W=0\).
We set \(\eta:=V_0W\).
By Lemma \ref{lem:app2_weighted_profile}, \(V_0\in X_\gamma\) and hence \(\eta=V_0W\in X_\gamma\)
by Lemma \ref{lem:app2_weighted_basic_structure} $(iii).$
In view of Lemma \ref{lem:app2_weighted_basic_structure} $(i),$ $
\eta\in W^{2,s}_{rad}(\R^N)\cap H^2_{rad}(\R^N)
=
\mathcal X_s.$ 
Recalling that
$L_0W:=V_0^{-1}\mathcal L_{\mu_0}(V_0W),$
one has
\(\mathcal L_{\mu_0}\eta=0\).
Since \(\mathcal L_{\mu_0}\) is an isomorphism by
Lemma \ref{prop:app2_sobolev_isomorphism},
we must have \(\eta=0\).
As \(V_0>0\) on \(\R^N\), it follows that \(W=\eta/V_0=0\).
Thus, the operator \(L_0:Z_\gamma\to Y_\gamma\) is invertible.

The estimate \eqref{eq:app2_global_quotient_Z_bound} implies that
\(L_0^{-1}:Y_\gamma\to Z_\gamma\) is bounded.
Together with the boundedness of \(L_0\), this shows that
\(L_0:Z_\gamma\to Y_\gamma\) is an isomorphism.
\end{proof}

% Replacement for the proposition and proof only.
% Keep the original lemma and equation labels in the surrounding manuscript.

\begin{lemma}
\label{prop:analytic_rescaled_map}
For any \(\mu_0>0\), there exist \(\delta_0\in(0,\mu_0)\) and \(\varepsilon_0>0\) such that the map
\[
\mathcal F:
(\mu_0-\delta_0,\mu_0+\delta_0)\times B_{Z_\gamma}(0,\varepsilon_0)
\rightarrow Y_\gamma
\]
is well defined and real analytic. Here 
\begin{align}
\mathcal F(\mu,W)
:=&
-\Delta W
-
2\frac{\nabla V_0}{V_0}\cdot \nabla W
+
(1+W)\Bigl(B\bigl(V_0(1+W)\bigr)-B(V_0)\Bigr)
\notag\\
&
+\mu_0V_0^{\,p-2}A(V_0)(1+W)
-
\mu V_0^{\,p-2}(1+W)^{p-1}A\bigl(V_0(1+W)\bigr).
\label{eq:app2_corrected_rescaled_map}
\end{align}
Moreover, $
\mathcal F(\mu_0,0)=0$ and $
D_W\mathcal F(\mu_0,0)=L_0.$
\end{lemma}
\begin{proof}
Let \(\mu_0>0\) and \(0<\delta_0<\mu_0\) be given. Set $V_0=V_{\mu_0}$. It follows from \eqref{eq:app2_quotient_diff_part_bound} that the map
\[
W\mapsto -\Delta W-2\frac{\nabla V_0}{V_0}\cdot\nabla W
\]
is bounded and linear from \(Z_\gamma\) to \(Y_\gamma\), so it is real analytic. 

By Lemmas \ref{lem:app2_weighted_basic_structure} $(iii)$ and \ref{lem:app2_weighted_profile}, the map 
$W\mapsto V_0(1+W)\in X_{\gamma}$ 
is continuous and affine, so it is real analytic. Combining this with Lemmas \ref{lem:app2_AB_analytic} and  \ref{lem:app2_weighted_nemytskii} $(i)$--$(ii)$, we deduce that the maps 
\begin{equation*}
  W\mapsto \widetilde B(V_0(1+W))-\widetilde B(V_0)\in X_{\gamma},
\ \
W\mapsto A(V_0(1+W))\in Z_{\gamma}  
\end{equation*}
are real analytic, where \(\widetilde B:=B-1\).

By Lemma \ref{lem:app2_weighted_nemytskii} $(iii)$ and the continuous embedding \(Z_\gamma\hookrightarrow L^\infty(\R^N)\), there exists \(\varepsilon_0>0\) such that
$
W\mapsto(1+W)^{p-1}
$
is real analytic from \(B_{Z_\gamma}(0,\varepsilon_0)\) to \(Z_\gamma\) and \(|W|_\infty<1/2\) if \(\|W\|_{Z_\gamma}<\varepsilon_0\). By Lemmas \ref{lem:app2_weighted_basic_structure} $(iii)$ and \ref{lem:app2_weighted_coeffs}, we have $$\mu_0V_0^{\,p-2}A(V_0)(1+W)
-
\mu V_0^{\,p-2}(1+W)^{p-1}A\bigl(V_0(1+W)\bigr)\in Y_{\gamma}.$$ By recalling that multilinear continuous maps are analytic
and that sums and compositions of analytic maps are analytic, we conclude that
$
    \mathcal F:
    (\mu_0-\delta_0,\mu_0+\delta_0)\times B_{Z_\gamma}(0,\varepsilon_0)
    \longrightarrow Y_\gamma
$
is well defined and real analytic.

Clearly, \(\mathcal F(\mu_0,0)=0\). For \(\eta\in Z_\gamma\), using \eqref{eq:app2_corrected_rescaled_map}, a direct calculation yields
\[
\begin{aligned}
D_W\mathcal F(\mu_0,0)[\eta]
={}&-\Delta\eta
-2\frac{\nabla V_0}{V_0}\cdot\nabla\eta
+V_0B'(V_0)\eta+\mu_0V_0^{p-2}A(V_0)\eta\\ & -\mu_0\bigl((p-1)V_0^{p-2}A(V_0)
+V_0^{p-1}A'(V_0)\bigr)\eta\\
={}&-\Delta\eta
-2\frac{\nabla V_0}{V_0}\cdot\nabla\eta+\Bigl[V_0B'(V_0)
-\mu_0\bigl((p-2)V_0^{p-2}A(V_0)
+V_0^{p-1}A'(V_0)\bigr)\Bigr]\eta.
\end{aligned}
\] 
Recalling the definition of $L_0$ given by  \eqref{eq:app2_L0_quotient_expression}, we obtain $
D_W\mathcal F(\mu_0,0)=L_0.
$
This completes the proof.
\end{proof}

\begin{proof}[Proof of Theorem \ref{thm:intro_profiles_v4}]
Let \(\mu_0>0\) be arbitrary. By
Proposition \ref{prop:weighted_inverse_rescaled} and Lemma \ref{prop:analytic_rescaled_map}, the analytic implicit function
theorem yields an open interval \(I_0\subset(0,\infty)\) containing \(\mu_0\)
and a unique real analytic map \(W:I_0\to Z_\gamma\) such that
$W(\mu_0)=0$ and $\mathcal F(\mu,W(\mu))=0$, for $\mu\in I_0.$

For \(\mu\in I_0\), set
\begin{equation}\label{eq:app2_tilde_V_mu_definition}
\widetilde V_\mu:=V_0\bigl(1+W(\mu)\bigr).
\end{equation}
Since \(W\) is continuous, 
Lemma \ref{lem:app2_weighted_basic_structure} $(i)$ yields, after reducing
\(I_0\) if necessary, 
\(|W(\mu)|_\infty<1\) for any \(\mu\in I_0\). Hence
$1+W(\mu)>0$ on $\mathbb R^N.$

Since \(V_0\) satisfies \eqref{eq:app2_rescaled_dual_eq}
with \(\mu=\mu_0\), we obtain
\[
\begin{aligned}
-\Delta\widetilde V_\mu
&=
-V_0\Delta W
-2\nabla V_0\cdot\nabla W
-(1+W)\Delta V_0\\
&=
-V_0\Delta W
-2\nabla V_0\cdot\nabla W
+(1+W)
\bigl(\mu_0V_0^{p-1}A(V_0)-V_0B(V_0)\bigr).
\end{aligned}
\]
Using \eqref{eq:app2_corrected_rescaled_map} and \eqref{eq:app2_tilde_V_mu_definition}, we obtain
\[
\begin{aligned}
&-\Delta\widetilde V_\mu
+\widetilde V_\mu B(\widetilde V_\mu)
-\mu|\widetilde V_\mu|^{p-2}
\widetilde V_\mu A(\widetilde V_\mu)\\
&\quad=
V_0\Bigl[
-\Delta W
-2\frac{\nabla V_0}{V_0}\cdot\nabla W                                                                                     
+(1+W)\bigl(B(V_0(1+W))-B(V_0)\bigr)\\
&\quad\quad
+\mu_0V_0^{p-2}A(V_0)(1+W)
-\mu V_0^{p-2}(1+W)^{p-1}A(V_0(1+W))
\Bigr]\\
&\quad=
V_0\mathcal F(\mu,W(\mu)).
\end{aligned}
\]
Since \(V_0>0\), the identity
\(\mathcal F(\mu,W(\mu))=0\) is therefore equivalent to 
\(\widetilde V_\mu\) solving
\eqref{eq:app2_rescaled_dual_eq}. \cite[Theorem 1.2]{MR5014262} yields 
\(\widetilde V_\mu=V_\mu\).

Finally, Lemmas \ref{lem:app2_weighted_basic_structure} $(iii)$ and \ref{lem:app2_weighted_profile}  show that multiplication
by \(V_0\) defines a bounded linear operator from \(Z_\gamma\) to
\(X_\gamma\).
Consequently,
\(\mu\mapsto V_\mu=V_0+V_0W(\mu)\) is real analytic from \(I_0\) into
\(X_\gamma\).
Since \(\mu_0>0\) was arbitrary, the map
\(\mu\mapsto V_\mu\) is real analytic on \((0,\infty)\).
\end{proof}

\section{Proof of Theorem \ref{thm:strong}}\label{sec:generic_uniqueness}

\begin{proof}[Proof of Theorem \ref{thm:strong}]
Set
\[
\Sigma_Q:=\{\lambda\in I:Q'(\lambda)=0\}.
\]
By \((A_1)\), \(\Sigma_Q\) is discrete in \(I\) and at most countable. Since \(I\setminus\Sigma_Q\) is open, by \cite[Chapter 1, Theorem 1.3]{SteinShakarchi2005}, there exist an at most
countable index set \(\mathcal A\) and a family \(\{I_m\}_{m\in \mathcal A}\)
of pairwise disjoint open intervals such that
\[
I\setminus\Sigma_Q=\bigcup_{m\in \mathcal A}I_m.
\]  
Since \(Q'\) has a fixed nonzero sign on each \(I_m\), $
Q|_{I_m}:I_m\to J_m:=Q(I_m)$
is a real analytic diffeomorphism with inverse
\(\psi_m:J_m\to I_m\).

For $i,j \in \mathcal{A}$ with $i \neq j$, set
\[
\Delta_{ij}(c):=E(\psi_j(c))-E(\psi_i(c)),\quad c\in J_i\cap J_j.
\]
Set
\[
Z_{ij}:=\{c\in J_i\cap J_j:E(\psi_j(c))-E(\psi_i(c))=0\}.
\]
By \((A_2)\),
\begin{equation*}
\begin{aligned}
\Delta_{ij}'(c)
&=E'(\psi_j(c))\psi_j'(c)-E'(\psi_i(c))\psi_i'(c)\\
&=-\psi_j(c)Q'(\psi_j(c))\psi_j'(c)
  +\psi_i(c)Q'(\psi_i(c))\psi_i'(c)\\
&=-\psi_j(c)+\psi_i(c).
\end{aligned}
\end{equation*}
Combining this with
\(I_i\cap I_j=\varnothing\), we conclude that \(\Delta_{ij}\) is strictly
monotone on \(J_i\cap J_j\).
Hence, \(Z_{ij}\) cannot contain more than one point.

For \(c\in\mathcal N\setminus Q(\Sigma_Q)\), there exist
\(\lambda_1\ne\lambda_2\) such that
\[
Q(\lambda_1)=Q(\lambda_2)=c,
\quad E(\lambda_1)=E(\lambda_2),
\quad \lambda_1,\lambda_2\notin \Sigma_Q.
\]
Thus, there exist $i,j \in \mathcal{A}$ with $i \neq j$ such that
\(\psi_i(c)=\lambda_1\) and \(\psi_j(c)=\lambda_2\), and therefore \(c\in Z_{ij}\).
It follows that
\[
\mathcal N
\subset
Q(\Sigma_Q)
\cup
\bigcup_{\substack{i,j\in \mathcal A, i\ne j}}
Z_{ij}.
\]
Since \(Q(\Sigma_Q)\) and the union of the \(Z_{ij}\) are at most countable, so is \(\mathcal N\).

Assume that \((A_3)\) holds.
Let \(K\) be a compact subset of \(\mathcal M\).
By \((A_3)\), \(Q^{-1}(K)\) is a compact subset of \(I\), which implies that there is a closed interval \([a,b]\subset I\) containing \(Q^{-1}(K)\). Since \(\Sigma_Q\) is discrete in \(I\), \(\Sigma_Q\cap[a,b]\) is compact and discrete, and hence finite.
Thus \([a,b]\setminus\Sigma_Q\) is a finite union of intervals.
Since each such interval is connected, it is contained in one of the \(I_m\). Consequently, \([a,b]\) intersects only finitely many of the intervals \(I_m\).
Denote them by \(I_{m_1},\ldots,I_{m_L}\), where
\(m_j\in\mathcal A\), \(1\le j\le L\).

For \(c\in\mathcal N\cap K\),  \(Q^{-1}(c)\subset [a,b]\). If \(c\in Q(\Sigma_Q)\), then \(c\in Q(\Sigma_Q\cap[a,b])\).
Otherwise, arguing as in the first part of the proof, we find that
\(c\in Z_{m_i m_j}\) for some \(1\le i,j\le L\) with \(i\ne j\).
It follows that
\[
\mathcal N\cap K
\subset
Q(\Sigma_Q\cap[a,b])
\cup
\bigcup_{1\le i,j\le L, i\ne j}
Z_{m_i m_j}.
\]
Thus, \(\mathcal N\cap K\) is finite.

Suppose on the contrary that \(c^*\in\mathcal M\) is an accumulation point of \(\mathcal N\). Then there exist $c_k\in\mathcal N\setminus\{c^*\}$ such that $
c_k\to c^*.$ The set \(\{c^*\}\cup\{c_k\}_{k\ge1}\) is compact and contained in \(\mathcal M\).
This contradicts the fact that \(\mathcal N\cap K\) is finite
for any compact subset \(K\) of \(\mathcal M\).
Thus, \(\mathcal N\) is discrete in \(\mathcal M\).
\end{proof}

\section{Proof of Theorem  \ref{thm:exceptional_masses}}
\label{sec:app_quasilinear}
In this section, we prove Theorem \ref{thm:exceptional_masses}.
Recall that
\[
Q(\lambda):=\frac12\int_{\R^N}u_\lambda^2\,\dd x,
\  \
 E(\lambda):=J(u_\lambda).
\]
The energy functional $J$ is given by \eqref{eq:ql_energy}.
We first show that $Q$ and $E$ are real analytic.

\begin{lemma}
\label{prop:app2_observables_analytic} Let $N\ge2$ and $2< p<2\cdot2^*.$ Then the maps \(Q,E:(0,\infty)\to\R\) are real analytic.
\end{lemma}

\begin{proof}
The maps \(V\mapsto f(V)^2\), \(V\mapsto f'(V)^2\), and
\(V\mapsto f(V)^2f'(V)^2\) are real analytic by
Lemma \ref{lem:app2_weighted_nemytskii} $(i)$--$(ii)$, with values in
\(X_\gamma\), \(Z_\gamma\), and \(Z_\gamma\), respectively.
As \(X_\gamma\) is continuously embedded into \(L^1(\R^N)\cap H^1(\R^N)\)
and \(Z_\gamma\) into \(L^\infty(\R^N)\) by
Lemma \ref{lem:app2_weighted_basic_structure} $(i)$--$(ii)$,
these maps are also real analytic with values in
\(L^1(\R^N)\), \(L^\infty(\R^N)\), and \(L^\infty(\R^N)\), respectively.
The real analyticity of the maps
\(V\mapsto f'(V)^2|\nabla V|^2\) and
\(V\mapsto f(V)^2f'(V)^2|\nabla V|^2\)
from \(X_\gamma\) to \(L^1(\R^N)\) follows from the preceding
analyticity results and the fact that multilinear continuous maps
and compositions of real analytic maps are real analytic. 
Thus the maps \(V\mapsto\int_{\R^N}f(V)^2\,\dd y\),
\(V\mapsto\int_{\R^N}f'(V)^2|\nabla V|^2\,\dd y\), and
\(V\mapsto\int_{\R^N}f(V)^2f'(V)^2|\nabla V|^2\,\dd y\)
are real analytic on \(X_\gamma\).

By the change of variables \(y=\sqrt\lambda x\), with \(\mu=\lambda^{-1}\), we have
\begin{equation*}
    Q(\lambda)
    =\frac{\lambda^{-N/2}}{2}\int_{\R^N}f(V_\mu)^2\,\dd y,
\end{equation*}
\begin{equation*}
    \int_{\R^N}|\nabla u_\lambda|^2\,\dd x
    =\lambda^{1-N/2}\int_{\R^N}f'(V_\mu)^2|\nabla V_\mu|^2\,\dd y,
\end{equation*}
\begin{equation*}
    \int_{\R^N}u_\lambda^2|\nabla u_\lambda|^2\,\dd x
    =\lambda^{1-N/2}\int_{\R^N}f(V_\mu)^2f'(V_\mu)^2|\nabla V_\mu|^2\,\dd y.
\end{equation*}
The map \(\mu\mapsto V_\mu\in X_\gamma\) is real analytic on $(0, \infty)$ by
Theorem \ref{thm:intro_profiles_v4}.
Therefore, the three functions on the left-hand sides are real analytic on \((0,\infty)\).

Multiplying \eqref{eq:1.1} by \(u_\lambda\) and integrating by parts, we have
\[
    \int_{\R^N}u_\lambda^p\,\dd x
    =\int_{\R^N}|\nabla u_\lambda|^2\,\dd x
    +4\int_{\R^N}u_\lambda^2|\nabla u_\lambda|^2\,\dd x
    +2\lambda Q(\lambda).
\]
Substituting this in \eqref{eq:ql_energy}, we obtain
\[
    E(\lambda)
    =\left(\frac12-\frac1p\right)
      \int_{\R^N}|\nabla u_\lambda|^2\,\dd x+\left(1-\frac4p\right)\int_{\R^N}u_\lambda^2|\nabla u_\lambda|^2\,\dd x
      -\frac{2\lambda}{p}Q(\lambda).
\]
Therefore, the map \(E\) is real analytic on \((0,\infty)\).
\end{proof}

\begin{lemma}
\label{prop:app2_slope_identity} Let $N\ge2$ and $2< p<2\cdot2^*.$ Then $E'(\lambda)=-\lambda Q'(\lambda)$ for $\lambda>0$.
\end{lemma}

\begin{proof}
By \cite[Corollary 1.1]{MR5014262}, we have
\[
    E'(\lambda)
    =-\frac{\lambda}{2}\frac{\dd}{\dd\lambda}
      \int_{\R^N}u_\lambda^2\,\dd x
    =-\lambda Q'(\lambda).
\]
\end{proof}
To complete the proof of Theorem \ref{thm:exceptional_masses},
we distinguish two cases, depending on the value of $p$.

\subsection{\texorpdfstring{$2+\frac{4}{N}< p<4+\frac{4}{N}$}{2 + 4/N < p < 4 + 4/N}}

\begin{lemma}
\label{prop:lower_endpoint_behavior}
Let \(2\le N\le4\) and $2+\frac4N<p<4+\frac4N$.
Then
\[
\lim_{\lambda\to\infty}Q(\lambda)=\infty,
    \quad
    \lim_{\lambda\to0^+}Q(\lambda)=
        \infty.
\]
\end{lemma}

\begin{proof}
The low-frequency limit follow from \cite[Theorem 1.3]{MR5014262}. By \eqref{eq:1.1}, we obtain
\[
\begin{aligned}
    \int_{\mathbb R^N}|\nabla u_\lambda|^2\,\dd x
      +4\int_{\mathbb R^N}u_\lambda^2|\nabla u_\lambda|^2\,\dd x
      +2\lambda Q(\lambda) &=\int_{\mathbb R^N}u_\lambda^p\,\dd x,
\end{aligned}
\]
which implies that
\[
2\lambda Q(\lambda)\le\int_{\mathbb R^N}u_\lambda^p\,\dd x,\quad
    \int_{\mathbb R^N}u_\lambda^2|\nabla u_\lambda|^2\,\dd x
      \le \frac{1}{4}\int_{\mathbb R^N}u_\lambda^p\,\dd x.
\]
Combining this with \cite[Theorem 18]{DalPassoGarcke1999}, we obtain
\begin{align*}
  \int_{\mathbb R^N}u_\lambda^p\,\dd x
    &  \le C(2Q(\lambda))^{\frac{4N-p(N-2)}{2(N+2)}}
        \left(\int_{\mathbb R^N}u_\lambda^2|\nabla u_\lambda|^2\,\dd x\right)^{\frac{N(p-2)}{2(N+2)}}  \\  &
    \le C(2Q(\lambda))^{\frac{4N-p(N-2)}{2(N+2)}}
        \left(\int_{\mathbb R^N}u_\lambda^p\,\dd x\right)^{\frac{N(p-2)}{2(N+2)}},  
\end{align*}
and thus
$2\lambda Q(\lambda)\le C(2Q(\lambda))^{\frac{4N-p(N-2)}{4N+4-Np}}.$

Noting that $
    \frac{4N-p(N-2)}{4N+4-Np}-1
      =\frac{2(p-2)}{4N+4-Np}>0,$ 
we have
\begin{equation}\label{eq:ql_mass_lower_bound_large_lambda}
    2Q(\lambda)\ge
    C\lambda^{(4N+4-Np)/(2(p-2))},\quad \lambda\ge1.
\end{equation}
Thus \(2Q(\lambda)\to\infty\) as \(\lambda\to\infty\).
\end{proof}

\begin{proposition}
\label{prop:ql_intermediate_exceptional_masses}
Let \(2\le N\le4\) and $2+\frac4N<p<4+\frac4N$. Then \(\mathcal N\) is discrete in $(0,\infty)$.
\end{proposition}

\begin{proof}
By Lemmas \ref{prop:app2_observables_analytic}, \ref{prop:app2_slope_identity},
and \ref{prop:lower_endpoint_behavior}, and Theorem \ref{thm:strong}, we obtain that $\mathcal{N}$ is at most countable.
Let \(K\) be a nonempty compact subset of \((0,\infty)\). 
By Lemma \ref{prop:lower_endpoint_behavior}, there exist
\(0<a<b<\infty\) such that $
    Q^{-1}(K)\subset[a,b].$
Arguing as in the proof of Theorem \ref{thm:strong}, we obtain that \(\mathcal N\cap K\) is finite. Thus, \(\mathcal N\) is discrete in \((0,\infty)\).
\end{proof}

\subsection{\texorpdfstring{$2<p\le2+\frac4N$}{2 < p <= 2 + 4/N}}

\begin{lemma}
\label{prop:ql_subcritical_mass_bounds}
Let \(2\le N\le4\) and \(2<p<2+\frac4N\). Then
\begin{equation*}
    \lim_{\lambda\to 0^+}Q(\lambda)=0,
    \quad
    \lim_{\lambda\to\infty}Q(\lambda)=\infty.
\end{equation*}
\end{lemma}

\begin{proof}
By \cite[Theorem 1.3]{MR5014262}, we obtain $Q(\lambda)\to 0$ as $  \lambda\to 0^+$.
Testing \eqref{eq:1.1} with \(u_\lambda\) and applying the Gagliardo--Nirenberg inequality give
\begin{align*}
   |u_\lambda|_p^p&= |\nabla u_\lambda|_2^2
    +4\int_{\R^N}u_\lambda^2|\nabla u_\lambda|^2\,\dd x+\lambda|u_\lambda|_2^2,
\end{align*}
and
\begin{align}\label{eq:ql_subcritical_gn}
    |u_\lambda|_p^p
    &\le C|\nabla u_\lambda|_2^{\frac{N(p-2)}2}
          |u_\lambda|_2^{p-\frac{N(p-2)}2}.
\end{align}
Since \(\lambda>0\), we have, in particular,
 $|\nabla u_\lambda|_2^2\le|u_\lambda|_p^p$ and $ \lambda|u_\lambda|_2^2\le|u_\lambda|_p^p.$ 
Combining this with \eqref{eq:ql_subcritical_gn}, we obtain $
    |u_\lambda|_p^{p(1-\frac{N(p-2)}4)}
    \le C|u_\lambda|_2^{p-\frac{N(p-2)}2},$
and thus $
    \lambda^{1-\frac{N(p-2)}4}
    \le C|u_\lambda|_2^{p-2},$
which implies $Q(\lambda)\to \infty$ as \(\lambda\to\infty\). We complete the proof.
\end{proof}

\begin{lemma}
\label{lem:ql_critical_mass_bounds}
Let \(2\le N\le4\) and \(p=2+\frac4N\). Then there exists \(\varepsilon>0\) such that
\[
    Q'(\lambda)>0\quad\text{for}\ 0<\lambda<\varepsilon
    \quad \text{and}\quad
   \lim_{\lambda \to \infty} Q(\lambda)=\infty.
\]
\end{lemma}

\begin{proof}
The first assertion follows from \cite[Theorem 1.3]{MR5014262}. From \eqref{eq:ql_mass_lower_bound_large_lambda}, which remains valid with the same proof for \(p=2+\frac4N\), we obtain $$\lim_{\lambda \to \infty} Q(\lambda)= \infty.$$
\end{proof}

\begin{proposition}\label{prop:ql_subcritical_exceptional_masses}
Let \(2\le N\le4\) and \(2<p\le 2+\frac4N\). Then $\mathcal{N}$ is discrete in $(0,\infty)$.
\end{proposition}

\begin{proof}
We consider first the case when $2<p<2+\frac{4}{N}$. By Lemma \ref{prop:ql_subcritical_mass_bounds}, \(\mathcal M=Q((0,\infty))=(0,\infty)\). Lemmas \ref{prop:app2_observables_analytic},
\ref{prop:app2_slope_identity}, and \ref{prop:ql_subcritical_mass_bounds} show that \((A_1)\)--\((A_3)\) hold.
The conclusion follows from Theorem \ref{thm:strong}.

Next, let $p=2+\frac{4}{N}$.
We shall use the notation of the proof of Theorem \ref{thm:strong}. Let \(K\) be an arbitrary nonempty compact subset of \((0,\infty)\). By Lemma \ref{lem:ql_critical_mass_bounds},
\(Q^{-1}(K)\subset(0,R)\) for some \(R>0\), and \(Q'>0\)
for sufficiently small \(\lambda>0\).

By real analyticity and the positivity of \(Q'\) near zero, there are only finitely many points in \(\Sigma_Q\cap(0,R)\).
The interval \((0,R)\) intersects only finitely many of the intervals \(I_m\). 
We label the intervals \(I_{m_1},\ldots,I_{m_L}\) in increasing order. By Lemma \ref{prop:app2_slope_identity}, for \(1\le i<j\le L\)
with \(J_{m_i}\cap J_{m_j}\ne\varnothing\), we have
\[
\begin{aligned}
\frac{d}{dc}\bigl[E(\psi_{m_j}(c))-E(\psi_{m_i}(c))\bigr]
&=\frac{E'(\psi_{m_j}(c))}{Q'(\psi_{m_j}(c))}
 -\frac{E'(\psi_{m_i}(c))}{Q'(\psi_{m_i}(c))}\\
&=\psi_{m_i}(c)-\psi_{m_j}(c)
<0,
\quad  c\in J_{m_i}\cap J_{m_j}.
\end{aligned}
\]
Thus the map \(c\mapsto E(\psi_{m_j}(c))-E(\psi_{m_i}(c))\)
is strictly decreasing on \(J_{m_i}\cap J_{m_j}\),
and so has at most one zero.

Since \(Q^{-1}(K)\subset(0,R)\), any mass in
\((\mathcal N\cap K)\setminus Q(\Sigma_Q)\) belongs to \(Z_{m_i m_j}\)
for some \(1\le i<j\le L\), and hence
\[
\mathcal N\cap K
\subset Q(\Sigma_Q\cap(0,R))
\cup\bigcup_{1\le i<j\le L}Z_{m_i m_j}.
\]
The set on the right-hand side is finite, so \(\mathcal N\cap K\) is finite.
Thus, \(\mathcal N\) is discrete in \((0,\infty)\).            
\end{proof}

\begin{proof}[Proof of Theorem  \ref{thm:exceptional_masses}] 
Theorem \ref{thm:exceptional_masses} follows from
Propositions 
\ref{prop:ql_intermediate_exceptional_masses}
and \ref{prop:ql_subcritical_exceptional_masses}.
\end{proof}

\section{Proof of Theorem \ref{thm:ql_orbital_stability}}
\label{sec:ql_orbital_stability}

\begin{proof}[Proof of Theorem \ref{thm:ql_orbital_stability}]
{\em Step 1.}
Set $v=h(u)$. Then $v$ is a local minimizer of $w\mapsto J(f(w))$ in $H^1(\mathbb{R}^N)$
under the constraint $|f(w)|_2^2=2c$. Since
\[
\left.\frac{\dd}{\dd t}\left(\frac12 |f(tv)|_2^2\right)\right|_{t=1}
=\int_{\R^N} f(v)f'(v)v\,\dd x>0,
\]
there exists a Lagrange multiplier $\lambda_0\in\R$ such that
$v$ solves \eqref{eq:intro_dual_semilinear} with $\lambda=\lambda_0$.

For $\sigma>0$, set $
u_\sigma(x):=u(\sigma^{-1/N}x).$
Then $
|u_\sigma|_2^2=\sigma|u|_2^2$, and 
\[
J(u_\sigma)=\sigma^{1-2/N}\left(\frac12|\nabla u|_2^2+\frac14|\nabla(u^2)|_2^2\right)
-\frac{\sigma}{4}|u|_4^4.
\]
The Pohozaev identity gives
\begin{equation}\label{eq:ql_orbit_scaling_derivative}
\frac{N-2}{N}\left(\frac12|\nabla u|_2^2
+\frac14|\nabla(u^2)|_2^2\right)-\frac14|u|_4^4
=-\lambda_0c.
\end{equation}
If $N=2$, this yields
$\lambda_0>0$.
Assume now that $N\ge3$.
Differentiating $J(u_\sigma)$ with respect to $\sigma$ and using
\eqref{eq:ql_orbit_scaling_derivative}, we obtain
\[
\frac{\dd}{\dd\sigma}J(u_\sigma)
=\frac{N-2}{N}\bigl(\sigma^{-2/N}-1\bigr)
 \left(\frac12|\nabla u|_2^2+\frac14|\nabla(u^2)|_2^2\right)
-\lambda_0c.
\]
If $\lambda_0\le0$, then $J(u_\sigma)<J(u)$
for $\sigma\in(0,1)$.

For each fixed $\sigma\in(0,1)$, there exists a sequence $\{w_j\}\subset C_c^{\infty}(\mathbb{R}^N)$ which converges to $u_\sigma$ in $X$. Choose $\psi\in C_c^\infty(\R^N)$ with $|\psi|_2=1$
and set $
b_j(x):=(2c-|w_j|_2^2)^{1/2}
j^{-N/2}\psi((x-y_j)/j)$ 
for all sufficiently large $j$, where $y_j$ is chosen so that $w_j$ and $b_j$
have disjoint supports.
Then the function $z_j:=w_j+b_j$ belongs to $S_c$. A direct computation yields $
J(z_j)=J(w_j)+J(b_j)\to J(u_\sigma)$   
and   
\[
\limsup_{j\to\infty}d_X(z_j,u)
\le \lim_{j\to\infty}\bigl(d_X(z_j,w_j)+d_X(w_j,u)\bigr)=d_X(u_\sigma,u)+\sqrt{2c(1-\sigma)}.
\]
Given $\varepsilon>0$, we may choose $\sigma\in(0,1)$ sufficiently close
to $1$ and then $j$ sufficiently large so that $d_X(z_j,u)<\varepsilon$
and $J(z_j)<J(u)$.
This contradicts the local minimality of $u$ on $S_c$. Thus $\lambda_0>0$.

Suppose for contradiction that $u$ changes sign.
Write $u=u^+-u^-$, where $u^\pm:=\max\{\pm u,0\}$.
Testing \eqref{eq:1.1} with $u^+$ and $-u^-$, we obtain
\begin{equation}\label{eq:ql_orbit_nodal_testing}
|\nabla((u^\pm)^2)|_2^2-|u^\pm|_4^4
=-|\nabla u^\pm|_2^2-\lambda_0|u^\pm|_2^2.
\end{equation}
Let $m_\pm:=|u^\pm|_2^2$ and consider 
\[
z_t:=\sqrt{1+t/m_+}u^+-\sqrt{1-t/m_-}u^-,
\quad |t|<\min\{m_+,m_-\}.
\]
Then $|z_t|_2^2=(m_++t)+(m_--t)=2c$, so $z_t\in S_c$.
Moreover, $z_t\to z_0=u$ in $d_X$ as $t\to0$.  
Differentiating $J(z_t)$ twice at $t=0$ and using
\eqref{eq:ql_orbit_nodal_testing}, we obtain
\[
\left.\frac{\dd^2}{\dd t^2}J(z_t)\right|_{t=0}
=-\frac{|\nabla u^+|_2^2+\lambda_0m_+}{2m_+^2}
-\frac{|\nabla u^-|_2^2+\lambda_0m_-}{2m_-^2}<0.
\] 
This contradicts the local minimality of $u$.
Thus $u$ has constant sign.

In view of $\mathcal G_{-u}=\mathcal G_u$, we may assume that $u\ge0$. Elliptic regularity and the strong maximum principle imply that $u>0$ in $\R^N$. By
\cite[Theorem 1.2]{MR5014262}, $u$ is a translate of $u_{\lambda_0}$,
and hence $Q(\lambda_0)=\tfrac12|u|_2^2=c$.

{\em Step 2.}
Let $\varepsilon>0$ be sufficiently small.
Let $\{u_n\}$ be a sequence of nonnegative functions in $S_c$ such that
\begin{equation}\label{eq:ql_orbit_min_seq}
d_X(u_n,u)\le \varepsilon,\quad J(u_n)\to J(u).
\end{equation}
We claim that $\{u_n\}$ converges strongly, up to a subsequence, to a
nonnegative local minimizer of $J$ on $S_c$ in $d_X$.

By the Gagliardo--Nirenberg and Young inequalities, we obtain
\begin{equation}\label{eq:ql_orbit_GN}
\begin{aligned}
\int_{\R^N}|u_n^2|^2\,\dd x
&\le C\left(\int_{\R^N}|u_n^2|\,\dd x\right)^{\frac{4}{N+2}}
       \left(\int_{\R^N}|\nabla(u_n^2)|^2\,\dd x\right)^{\frac{N}{N+2}}\\
&\le \frac12\int_{\R^N}|\nabla(u_n^2)|^2\,\dd x
     +C\left(\int_{\R^N}|u_n^2|\,\dd x\right)^2.
\end{aligned}
\end{equation}
Combining this with \eqref{eq:ql_orbit_min_seq} yields that both $\{u_n\}$ and $\{u_n^2\}$
are bounded in $H^1(\R^N)$. Thus there exists a subsequence such that
\[
\begin{aligned}
u_n   &\rightharpoonup w   &&\text{in }H^1(\R^N),\\
u_n^2 &\rightharpoonup w^2 &&\text{in }H^1(\R^N),\\
u_n   &\to w               &&\text{a.e. in }\R^N.
\end{aligned}
\]
By weak lower semicontinuity,
\[
d_X(w,u)
\le \liminf_{n\to\infty}\|u_n-u\|_{H^1}
+\liminf_{n\to\infty}\bigl|\nabla(u_n^2-u^2)\bigr|_2\le \liminf_{n\to\infty}d_X(u_n,u)\le\varepsilon.
\]
 
Setting $\delta:=2c-|w|_2^2$, we have
\begin{equation}\label{eq:ql_orbit_mass_defect_bound}
0\le\delta=\lim_{n\to\infty}|u_n-w|_2^2
\le \varepsilon^2.
\end{equation}
By the dominated convergence theorem,
\begin{equation}\label{eq:ql_orbit_l1_defect}
\int_{\R^N}|u_n^2-w^2|\,\dd x
=2c+\int_{\R^N}w^2\,\dd x
-2\int_{\R^N}\min\{u_n^2,w^2\}\,\dd x=\delta+o_n(1).
\end{equation}
By weak convergence, we have
\[
J(u_n)
=J(w)+\frac12\int_{\R^N}|\nabla(u_n-w)|^2\,\dd x+\frac14\int_{\R^N}
  \bigl(|\nabla(u_n^2-w^2)|^2-|u_n^2-w^2|^2\bigr)\,\dd x
  +o_n(1).
\]
Applying the Gagliardo--Nirenberg and Young inequalities to $u_n^2-w^2$
as in \eqref{eq:ql_orbit_GN} and using \eqref{eq:ql_orbit_l1_defect}, we obtain
\begin{equation}\label{eq:ql_orbit_energy_splitting}
J(u_n)
\ge J(w)+\frac12\int_{\R^N}|\nabla(u_n-w)|^2\,\dd x+\frac18\int_{\R^N}|\nabla(u_n^2-w^2)|^2\,\dd x
  -C\delta^2+o_n(1).
\end{equation}

By the local minimality of $u$ on $S_c$, there exists $r>0$ such that
$J(u)\le J(v)$ for all $v\in S_c$ with $d_X(v,u)<r$.
Set $\sigma:=2c/(2c-\delta)$, so that $w_\sigma\in S_c$.
Noting that $1\le\sigma\le 2c/(2c-\varepsilon^2)$ and
$d_X(u_s,u)\to0$ as $s\to1$, we have
\[
d_X(w_\sigma,u)
\le d_X(w_\sigma,u_\sigma)+d_X(u_\sigma,u)\le \sqrt{\sigma}\,d_X(w,u)+d_X(u_\sigma,u)\le \sqrt{\sigma}\,\varepsilon+d_X(u_\sigma,u)<r
\] for sufficiently small
$\varepsilon>0$.
Differentiating $J(w_s)$ with respect to $s$, we obtain
\[
\begin{aligned}
\frac{\dd}{\dd s}J(w_s)
&=\frac{N-2}{N}s^{-2/N}
  \int_{\R^N}\left(\frac12|\nabla w|^2
                   +\frac14|\nabla(w^2)|^2\right)\,\dd x
  -\frac14\int_{\R^N}|w|^4\,\dd x\\
&\le J(w)-\frac{2}{N}
  \int_{\R^N}\left(\frac12|\nabla w|^2
                   +\frac14|\nabla(w^2)|^2\right)\,\dd x,
  \quad s\ge1.
\end{aligned}
\]
By \eqref{eq:ql_orbit_scaling_derivative} and the continuity of $J$ with respect
to $d_X$, we may choose $\varepsilon>0$ so small that
\[
\begin{aligned}
\frac{\dd}{\dd s}J(w_s)
&\le J(u)-\frac{2}{N}\int_{\R^N}
  \left(\frac12|\nabla u|^2+\frac14|\nabla(u^2)|^2\right)\,\dd x
  +\frac{\lambda_0c}{2}\\
&=-\lambda_0c+\frac{\lambda_0c}{2}
 =-\frac{\lambda_0c}{2},\quad s\ge1.
\end{aligned}
\]

Integrating the differential inequality for $s\mapsto J(w_s)$ from $1$
to $\sigma$, we obtain
\[
J(u)\le J(w_\sigma)
\le J(w)-\frac{\lambda_0c}{2}(\sigma-1)=J(w)-\frac{\lambda_0c\,\delta}{2(2c-\delta)}
 \le J(w)-\frac{\lambda_0}{4}\delta.
\]
Combining this with
\eqref{eq:ql_orbit_mass_defect_bound} and \eqref{eq:ql_orbit_energy_splitting} and choosing $\varepsilon>0$
so small that $C\varepsilon^2\le\lambda_0/8$, we obtain
\[
J(u_n)-J(u)
\ge \frac{\lambda_0}{8}\delta
 +\frac12\int_{\R^N}|\nabla(u_n-w)|^2\,\dd x+\frac18\int_{\R^N}|\nabla(u_n^2-w^2)|^2\,\dd x+o_n(1).
\]
This yields
$\delta=0$ and $d_X(u_n,w)\to0$ since $J(u_n)\to J(u)$ and $\lambda_0>0$.
In particular, $w\in S_c$ and $J(w)=J(u)$. 
Since $d_X(w,u)\le\varepsilon<r$,  $w$ is a nonnegative local minimizer of $J$ on $S_c$.

{\em Step 3.}
By Step 1, there exist $\lambda_1>0$
and $y\in\R^N$ such that $
w=u_{\lambda_1}(\cdot-y)$.
As in \eqref{eq:ql_orbit_scaling_derivative}, the Pohozaev identity for $w$ gives
\begin{equation*}
\lambda_1 c
=\frac14\int_{\R^N}|w|^4\,\dd x
-\frac{N-2}{N}\int_{\R^N}
\left(\frac12|\nabla w|^2+\frac14|\nabla(w^2)|^2\right)\,\dd x.
\end{equation*}
Combining this with \eqref{eq:ql_orbit_scaling_derivative} and the equality $J(w)=J(u)$, we obtain
\[
2Nc(\lambda_1-\lambda_0)
=2\int_{\R^N}\bigl(|\nabla w|^2-|\nabla u|^2\bigr)\,\dd x+\int_{\R^N}\bigl(|\nabla(w^2)|^2-|\nabla(u^2)|^2\bigr)\,\dd x.
\]
Hence $|\lambda_1-\lambda_0|\le C d_X(w,u)\le C\varepsilon$,
where $C$ depends only on $u$, $c$, and $N$.

By Lemmas \ref{prop:app2_observables_analytic}, \ref{prop:lower_endpoint_behavior} and \ref{lem:ql_critical_mass_bounds},  $\lambda_0$ is an isolated
zero of $Q-c$. We conclude that $\lambda_1=\lambda_0$ for sufficiently small $\varepsilon>0$. Thus, every sequence of nonnegative functions in $S_c$ satisfying
\eqref{eq:ql_orbit_min_seq} has a subsequence that converges to a translate of $u$.

{\em Step 4.} We now extend the compactness result of Step 3 to sequences of
complex-valued functions.
Set
\[
\operatorname{dist}(z,\mathcal G_u):=\inf_{w\in\mathcal G_u}d_X(z,w).
\]
Let $\{z_n\}\subset X_{\mathbb C}$ be a sequence such that
\begin{equation}\label{eq:ql_orbit_mass_energy}
\int_{\R^N}|z_n|^2\,\dd x=2c\quad \text{and} \ \ J(z_n)\to J(u).
\end{equation}
By \cite[Lemma 2.4]{MR3926043}, we obtain that the map $z\mapsto |z|$  is continuous at $u=|u|$ with respect to $d_X$. Thus, for $\varepsilon$ as in \eqref{eq:ql_orbit_min_seq}, there exists $\delta>0$ such that $d_X(|z|,u)<\varepsilon$ when $d_X(z,u)<\delta$.
Assume that $\sup_{n\ge1}\operatorname{dist}(z_n,\mathcal G_u)< \delta $.
Up to a phase shift and a spatial translation of each $z_n$, we may assume that $d_X(z_n,u)<\delta$ for every $n$.

By the local minimality of $u$ on $S_c$, we have $
J(u)\le J(|z_n|)\le J(z_n).$ 
Combining this with \eqref{eq:ql_orbit_mass_energy} yields $J(|z_n|)\to J(u)$. Thus the 
compactness result in Step 3 yields
\begin{equation}\label{eq:ql_orbit_modulus_convergence}
|z_n|\to U:=u(\cdot-y)\quad  \text{in}\ d_X
\end{equation}
for some
$y\in\R^N$, up to a subsequence. Moreover, we have
\[
|\nabla z_n|_2^2-|\nabla|z_n||_2^2
=2\bigl(J(z_n)-J(|z_n|)\bigr)\to0.
\] Then $z_n$ is bounded in $X_{\mathbb{C}}$. We may assume that
$z_n\rightharpoonup z$ in $H^1$ and $z_n\to z$ a.e.

Noting that $|z|=U$, we have
\[
\int_{\R^N}|\nabla U|^2\,\dd x
\le \int_{\R^N}|\nabla z|^2\,\dd x
\le \liminf_{n\to\infty}\int_{\R^N}|\nabla z_n|^2\,\dd x
= \int_{\R^N}|\nabla U|^2\,\dd x.
\]
Since $
|z_n|_2^2=2c=|U|_2^2=|z|_2^2$, 
we conclude that $z_n\rightarrow z$ in $H^1(\mathbb{R}^N; \mathbb{C})$. Combining this with \eqref{eq:ql_orbit_modulus_convergence}, we obtain $d_X(z_n,z)\to0$. Since $U>0$ and $|\nabla z|_2=|\nabla U|_2$,
it follows that $z=e^{i\theta}U$ for some $\theta\in\R$.
It follows that $
\operatorname{dist}(z_n,\mathcal G_u)\to0.
$ 
Combining this with
\cite[Theorem 1.1]{MR2646070}, we obtain the orbital stability of
$\mathcal G_u$ by the standard argument of
Cazenave and Lions \cite{MR677997}. This completes the proof.
\end{proof}

\appendix
\section{Monotonicity of \texorpdfstring{$Q$}{Q} in the case
  \texorpdfstring{$4+4/N\le p<2\cdot 2^*$}{4 + 4/N <= p < 2·2*}}
Inspired by \cite[Proposition 4.6]{MR5014262}, we prove that $Q$ is strictly decreasing on $(0,\infty)$ when $4+\frac{4}{N}\le p<2\cdot 2^*$.
The proof does not rely on the analyticity of the positive solution branch.

\begin{proposition}
\label{prop:ql_mass_strictly_decreasing}
Let $N\ge2$ and $4+\frac4N\le p<2\cdot2^*.$ Then $Q^{\prime}(\lambda)<0$ for $\lambda>0$.
\end{proposition}

\begin{proof}    
Denote the linearized operator of \eqref{eq:1.1} at \(u_\lambda\) by
\[
    L_\lambda u
     = -(1+2u_{\lambda}^2)\Delta u-4u_{\lambda}\nabla u_{\lambda}\cdot\nabla u -(4u_{\lambda}\Delta u_{\lambda}+2|\nabla u_{\lambda}|^2)u
             -(p-1)u_{\lambda}^{p-2}u+\lambda u.
\]
By \cite[Proposition 3.1]{MR5014262}, \(L_\lambda\) has exactly one negative eigenvalue. In view of \cite[Proposition 1.2]{MR5014262}, the map \(\lambda\mapsto u_\lambda\) is of class \(C^1((0,\infty),H^1(\R^N))\).
Set
\[
w=\partial_{\lambda}u_{\lambda}
\quad\text{and}\quad
\xi=x\cdot \nabla u_{\lambda}+\frac{N}{2}u_{\lambda}.
\]
Differentiating both sides of \eqref{eq:1.1} with respect to \(\lambda\), we have $
L_{\lambda}w=-u_{\lambda}.$

By the proof of \cite[Proposition 4.6]{MR5014262}, we obtain
\begin{equation}\label{eq:app2_mass_variation_pairings}
\begin{aligned}
    \langle L_\lambda w,w\rangle&=-Q'(\lambda),\\
    \langle L_\lambda w,\xi\rangle&=-\int_{\R^N}u_\lambda\xi\,\dd x=0, \\ 
    \langle L_\lambda\xi,\xi\rangle
    &=2N\left(1+\frac N2\right)
       \int_{\R^N}u_\lambda^2|\nabla u_\lambda|^2\,\dd x\\
    &\quad+\frac N2\frac{p-2}{p}
       \left(2+\frac N2(2-p)\right)
       \int_{\R^N}u_\lambda^p\,\dd x.
\end{aligned}
\end{equation}
Combining the two identities from \cite[Proposition 1.1]{MR5014262}, we find that
\begin{equation}\label{eq:app2_scaling_identity_Nge3}
    \int_{\R^N}|\nabla u_\lambda|^2\,\dd x
    +(N+2)\int_{\R^N}u_\lambda^2|\nabla u_\lambda|^2\,\dd x
    =\frac{N(p-2)}{2p}\int_{\R^N}u_\lambda^p\,\dd x,
    \quad N\ge3.
\end{equation}
If \(N=2\), multiplying both sides of \eqref{eq:1.1} by \(\xi\) and integrating by parts, one has
\begin{equation}\label{eq:app2_scaling_identity_N2}
\begin{aligned}
    0&=\int_{\R^2}
       \bigl[-\Delta u_\lambda-u_\lambda\Delta(u_\lambda^2)
       +\lambda u_\lambda-u_\lambda^{p-1}\bigr]\xi\,\dd x\\
     &=\int_{\R^2}|\nabla u_\lambda|^2\,\dd x
       +4\int_{\R^2}u_\lambda^2|\nabla u_\lambda|^2\,\dd x
       -\frac{p-2}{p}\int_{\R^2}u_\lambda^p\,\dd x.
\end{aligned}
\end{equation}
By combining \eqref{eq:app2_scaling_identity_Nge3} and
\eqref{eq:app2_scaling_identity_N2} with
\eqref{eq:app2_mass_variation_pairings}, we obtain
\[
\langle L_\lambda\xi,\xi\rangle
    =\left(2-\frac{N(p-2)}2\right)
      \int_{\R^N}|\nabla u_\lambda|^2\,\dd x+(N+2)\left(N+2-\frac{N(p-2)}2\right)
      \int_{\R^N}u_\lambda^2|\nabla u_\lambda|^2\,\dd x.
\]

Noting that $4+\frac4N\le p<2\cdot2^*$, we have $N+2-\frac{N(p-2)}2\le 0$, which implies 
\begin{equation}\label{eq:app2_scaling_negative_direction}
    \langle L_\lambda\xi,\xi\rangle<0.
\end{equation}
If \(Q'(\lambda)>0\), then \eqref{eq:app2_mass_variation_pairings} implies that \(L_\lambda\) has at least two negative eigenvalues, which is a contradiction.
Thus \(Q'(\lambda)\le0\).
Assume that \(Q'(\lambda)=0\). We consider the symmetric
matrix $K=(K_{ij})$ given by the restriction of $L_{\lambda}$ to the finite-dimensional space spanned by $\{w,u_{\lambda},\xi\}$. Thus 
\[
    K=
    \begin{pmatrix}
        0&-|u_\lambda|_2^2&0\\
        -|u_\lambda|_2^2&\langle L_\lambda u_\lambda,u_\lambda\rangle&\langle L_\lambda u_\lambda,\xi\rangle\\
        0&\langle L_\lambda u_\lambda,\xi\rangle&\langle L_\lambda \xi,\xi\rangle
    \end{pmatrix}.
\]
A direct calculation yields 
\begin{equation}\label{eq:app2_determinant_positive}
    \det K=-|u_\lambda|_2^4\langle L_\lambda \xi,\xi\rangle>0.
\end{equation}
By \eqref{eq:app2_scaling_negative_direction} and the fact that \(L_\lambda\) has exactly one negative eigenvalue,  \(K\) has exactly one negative eigenvalue. Hence, \(\det K\le0\), which contradicts \eqref{eq:app2_determinant_positive}. This completes the proof.
\end{proof}

\subsection*{Acknowledgments} 
C. Wu is supported by NSFC (No. 12071266). Y. Liu is supported by NSFC (No. 12101020).

\raggedbottom
\begingroup
\makeatletter
\DeclareFontFamily{TU}{jlmsbib}{}
\DeclareFontShape{TU}{jlmsbib}{m}{n}
  {<-> \UnicodeFontFile{STIXTwoText-Regular.otf}{\UnicodeFontTeXLigatures +pnum;}}{}
\DeclareFontShape{TU}{jlmsbib}{m}{it}
  {<-> \UnicodeFontFile{STIXTwoText-Italic.otf}{\UnicodeFontTeXLigatures +pnum;}}{}
\DeclareFontShape{TU}{jlmsbib}{b}{n}
  {<-> \UnicodeFontFile{STIXTwoText-Bold.otf}{\UnicodeFontTeXLigatures +pnum;}}{}
\DeclareFontShape{TU}{jlmsbib}{bx}{n}{<->ssub * jlmsbib/b/n}{}
\renewcommand{\bibsection}{%
  \@startsection{section}{1}{\z@}{12pt}{2.4pt}{%
    \fontencoding{TU}\fontfamily{jlmsbib}\fontseries{b}\fontshape{n}%
    \fontsize{10}{12}\selectfont}*{%
    \texorpdfstring{R\kern.165em E\kern.165em F\kern.165em E\kern.165em R\kern.165em E\kern.165em N\kern.165em C\kern.165em E\kern.165em S}{REFERENCES}}}
\renewcommand{\bibfont}{%
  \fontencoding{TU}\fontfamily{jlmsbib}\fontseries{m}\fontshape{n}%
  \fontsize{8.5}{11.5}\selectfont}
\renewcommand{\@bibsetup}[1]{%
  \setlength{\leftmargin}{16.2pt}%
  \setlength{\labelwidth}{11.2pt}%
  \setlength{\labelsep}{5pt}%
  \setlength{\itemindent}{0pt}%
  \setlength{\itemsep}{0pt}%
  \setlength{\parsep}{0pt}%
  \setlength{\topsep}{0pt}}
\makeatother
\hypersetup{urlcolor=black}

\endgroup

\end{document}